\documentclass[11pt,a4paper]{article}
\usepackage{authblk}

\usepackage[left=2.25cm,right=2.25cm,top=2cm,bottom=2cm]{geometry}
\usepackage{amsmath,amssymb,amsfonts,amsthm,bm}
\usepackage[shortlabels]{enumitem}
\usepackage{algorithm}
\usepackage{algorithmic}
\usepackage{graphicx}
\usepackage{tabularx}
\usepackage{multirow}
\usepackage{array}
\usepackage{epstopdf}
\usepackage{cite,comment}
\usepackage{url}
\usepackage{framed}
\usepackage{xcolor}
\usepackage{hyperref}
 \usepackage{float} 
\usepackage[title]{appendix}
\usepackage{booktabs}
\usepackage{makecell}
\usepackage[caption=false]{subfig}
\usepackage[font=scriptsize]{caption} 
\newtheorem{theorem}{Theorem}[section]
\newtheorem{lemma}[theorem]{Lemma}

\usepackage{tikz}
\usetikzlibrary{arrows.meta,positioning,shapes.geometric}

\theoremstyle{remark}
\newtheorem{remark}[theorem]{Remark}

\theoremstyle{definition}
\newtheorem{definition}[theorem]{Definition}

\numberwithin{equation}{section}

\begin{document}

\title{Generalized Nehari manifold optimization for high-index saddle points with applications to indefinite elliptic problems}
%Generalized Nehari manifold optimization for finding multiple saddle points and its application in indefinite variational problems

\author[1,2]{Zhaoxing Chen}
\author[3]{Wei Liu}
\author[2]{Ziqing Xie\thanks{Corresponding author.}}
\author[4]{Wenfan Yi}

\affil[1]{Institute of Natural Sciences, Shanghai Jiao Tong University,
Shanghai 200240, China;}

\affil[2]{MOE-LCSM, School of Mathematics and Statistics,
Institute of Interdisciplinary Studies,\protect\newline
Hunan Normal University, Changsha 410081, China;}

\affil[3]{College of Science, National University of Defense Technology,
Changsha 410073, China;}

\affil[4]{Hunan Provincial Key Laboratory of Intelligent Information
Processing and Applied Mathematics,\protect\newline
School of Mathematics, Hunan University, Changsha 410082, China;}

\date{}

%\begin{sloppypar}
\maketitle
\begingroup
\renewcommand{\thefootnote}{}
\footnotetext{E-mail addresses:
helloczx@sjtu.edu.cn (Z. Chen),
wl@nudt.edu.cn (W. Liu),
ziqingxie@hunnu.edu.cn (Z. Xie),
wfyi@hnu.edu.cn (W. Yi).}
\endgroup
\begin{abstract}
Computing saddle points with high Morse index is challenging because of their multiple unstable directions. 
In this paper, we develop a generalized Nehari manifold optimization method for a class of nonlinear functionals on an  infinite-dimensional real Hilbert space. 
For a prescribed Morse index $k$, we augment the standard Nehari constraint with $k-1$ additional constraints to define a generalized Nehari manifold.  
%Specifically, for saddle points with Morse index $k$ ($k$-saddles), a generalized Nehari manifold is introduced  by imposing $k-1$ additional constraints on the  Nehari manifold. 
Under suitable assumptions, we establish a variational characterization showing that nondegenerate saddle points of Morse index $k$ ($k$-saddles) are local minimizers of the functional restricted to the associated generalized Nehari manifold.
This characterization provides the basis for a manifold optimization framework for computing such saddle points. 
Then, global convergence of the resulting algorithm and a local R-linear convergence rate under appropriate assumptions are established. 
%Then a manifold optimization algorithm framework is introduced for computing $k$-saddles, with the global convergence and local linear convergence rate proved. 
%Finally, the proposed method is successfully applied to compute ground states of a class of semilinear elliptic equations with an indefinite variational structure, for which even the ground states have high Morse index. 
Finally, numerical experiments on a class of semilinear elliptic equations with an indefinite variational structure demonstrate the method’s applicability to computing ground states that are high-index saddle points of the associated variational functional.
% A generalized Nehari manifold optimization method is introduced for computing the saddles with Morse Index $k$ ($k$-saddles). When $k>1$, $k$-saddles generally possess more unstable directions than 1-saddles and are no longer local minimizers on the Nehari manifold. Hence the Nehari manifold optimization method (NMOM) [Z. Chen, W. Liu, Z. Xie, and W. Yi. {\em SIAM J. Sci. Comput.}, 47(4): A2098-A2126, 2025] is not applicable to computing these saddles. In this paper, the generalized Nehari manifold is used to establish the local minimization characterization of $k$-saddles, and   a Riemannian optimization framework is then introduced for computing $k$-saddles. The global convergence of the proposed algorithm and its local linear convergence rate are proved. Finally, the proposed method is successfully applied to the computation of ground states of an indefinite semilinear elliptic problem, where a jump behavior in the corresponding energy is observed numerically. 
% Moreover,  the numerical test further demonstrate the capability of the proposed method to compute multiple solutions of semilinear elliptic problems in both the definite and indefinite cases. 
\end{abstract}
\textbf{keywords:}
   generalized Nehari manifold optimization, $k$-saddles, global convergence, convergence rate, indefinite  variational problems 
\section{Introduction}\label{sec:intro}
Saddle points, including those with high Morse index, arise in models of nematic liquid crystals~\cite{Zhang-PRL_2020,Zhang_2021}, nonlinear optics~\cite{pankov2005periodic,Fukuizumi_2012}, and Bose–Einstein condensates (BECs)~\cite{2013BaoBEC,yin_revealing_2024,LIU-JCP_2023}. 
The Morse index (MI) of a critical point is the maximal dimension of a subspace on which the Hessian
%second Fr\'echet derivative 
at that point is negative definite. 
%However, as the MI increases, the saddle point generally possesses more unstable directions, which, together with the nonlinearity and nonconvexity of the  functional, make its  numerical computation increasingly challenging. 
%The presence of multiple negative-curvature directions makes high-index saddle points difficult to compute by standard energy-minimization methods. 
 Multiple negative-curvature directions prevent high-index saddle points from being characterized as unconstrained local energy minimizers. As the MI increases, the saddle point generally possesses more negative-curvature directions, which, together with the nonlinearity and nonconvexity of the  functional, make its  numerical computation increasingly challenging.   %% 陈兆兴：体现高指标鞍点的难点，而不只是鞍点的难点。这里提到的它无法成为无约束的局部极小并不只是高指标鞍点的难点，1-saddle也有这个困难。
This motivates alternative formulations that make the targeted saddle points accessible to stable numerical computation.

Indefinite variational problems provide an important class of examples in which high-index saddle points arise~\cite{pankov2005periodic,2010Themethod,de2017generalized,Fukuizumi_2012}. 
As a model problem and the main numerical application of this work, we consider the following semilinear elliptic equation: 
    \begin{align}\label{eq:perio_schro}
    - \Delta u(\mathbf{x}) - \lambda u(\mathbf{x}) = g(\mathbf{x})|u(\mathbf{x})|^{p-1}u(\mathbf{x}),  \;\; \mathbf{x} \in \Omega;   \quad u(\mathbf{x}) = 0 , \;\; \mathbf{x} \in \partial \Omega. 
    \end{align}
Here, $\Omega\subset\mathbb{R}^N$ is a bounded Lipschitz domain, %with Lipschitz boundary $\partial\Omega$, 
$\lambda\in\mathbb{R}$, and $g \in L^{\infty}(\Omega)$ satisfies $g(\mathbf{x})> 0$ a.e. $x\in \Omega$. 
The nonlinearity is superlinear and Sobolev-subcritical: $1<p<\infty$ for $N=1,2$ and $1<p<(N+2)/(N-2)$ for $N\geq3$. 

%This equation arises in the study of standing waves with frequency $-\lambda$ for nonlinear Schr\"odinger equations modeling laser beam propagation in optical fibres~\cite{Agrawal2007Nonlinear,FIBICH2001,Fukuizumi_2012}. 
Problems of this form arise in the study of standing waves with frequency $-\lambda$ for nonlinear Schr\"odinger equations modeling laser beam propagation in optical fibres~\cite{Agrawal2007Nonlinear,FIBICH2001,Fukuizumi_2012}.
For $u\in H^1_0(\Omega)$, the associated variational functional is 
\begin{align}\label{indefinite energy-sec1}
    E(u) = \frac {1}{2}\int_{\Omega} \left(|\nabla u|^2 - \lambda u^2\right) d\mathbf{x} - \frac{1}{p+1}\int_{\Omega} g|u|^{p+1}d\mathbf{x}.
\end{align}
Its quadratic part is indefinite whenever $\lambda>\lambda_1$, where $\lambda_1$ denotes the first Dirichlet eigenvalue of $-\Delta $. 
At any critical point $u$, the Hessian $E''(u)$ is negative definite on the negative spectral subspace of $-\Delta-\lambda I$,  whose dimension therefore provides a lower bound for the MI of $u$. 
This lower bound increases as $\lambda$ crosses successive Dirichlet eigenvalues, counted with multiplicity. 
%At any solution, the corresponding second Fr\'echet derivative is negative definite on the negative spectral subspace of $-\Delta-\lambda$. 
%Consequently, even the nontrivial solution with the least energy  may be a saddle point with a high MI, and  therefore cannot be obtained by direct unconstrained minimization of the energy functional.  
Consequently, a ground state, defined as a nontrivial critical point of least energy, can have a high MI. 
Such a state is not an unconstrained  local minimizer of the energy   functional.

Existing numerical approaches to saddle-point computation include local minimax (LMM) methods~\cite{LMMConvergence2002,LMM2001,LMM2005,VGO-LMM2019I} and dynamics-based methods~\cite{2011GAD,2012Shrinking_dimer,2019HiOSD,IMF2015,HiOSD-2025}. 
Additional approaches can be found in~\cite{2004Search,2008Yang,LWZ2017JSC,XYZ2015JCAM}. 
The LMM uses a two-level formulation that combines inner local maximization with outer local minimization. 
Different optimization strategies can be employed to solve the outer problem. 
Dynamics-based methods construct auxiliary dynamical systems in which the target saddle points become stable equilibria under suitable assumptions. 
These equilibria are then approximated using suitable numerical discretizations. 
%Both methods first establish a stable mathematical formulation for saddle point computation and then solve the resulting problem using suitable numerical discretization or optimization strategies.  
Both approaches replace the original saddle-point search with an auxiliary problem suited to numerical computation. 
%This shared idea also motivates the present work. 
The Nehari manifold optimization method (NMOM) developed in~\cite{CLXY2025SISC} provides a constrained minimization framework for computing index-one saddle points (1-saddles). 
Under suitable assumptions, it is shown in \cite{CLXY2025SISC} that nontrivial, nondegenerate 1-saddles are local minimizers of the energy restricted to the associated Nehari manifold. 
%It is proved that, under certain assumptions, the Nehari manifold can characterize all (nondegenerate and nontrivial) 1-saddles. 
Building on this characterization, NMOM combines retractions, tangential descent directions, and step-size search rules for nondegenerate 1-saddles in a manifold optimization framework. 
Its global convergence is established under suitable assumptions. 
%Based on this local minimization characterization, NMOM develops a manifold optimization algorithm framework for computing 1-saddles and establishes the global convergence. 
%This formulation allows suitable Riemannian optimization techniques to be adapted to index-one saddle-point computation.  
However, the local-minimization principle underlying NMOM does not directly extend to higher-index saddle points. 
%We therefore aim to establish a local minimization characterization of $k$-saddles ($k>1$) and develop the corresponding manifold optimization method.  
We therefore seek a constraint manifold adapted to the target MI and a convergent minimization method on that manifold.%% 陈兆兴：原版的思路是 NMOM的意义--NMOM的局限--本文的研究内容。但是现在的版本没有体现NMOM的意义的文字：This formulation allows suitable Riemannian optimization techniques to be adapted to index-one saddle-point computation. 

    %% LMM方法将鞍点计算转换成一个求解一个两层的局部极小极大问题, 其中外层的局部极小问题可以通过不同的优化策略求解。动力系统型方法将鞍点刻画成一个动力系统的平衡点，结合不同的数值离散和优化策略实现鞍点的计算。这些方法的共同思想都是先建立鞍点的稳定计算模型，再结合优化算法进行数值计算。本文宏观上也是从这一思想出发设计计算高指标鞍点的数值方法。近日，我们提出了计算1-saddle的Nehari流形优化方法。它将1-saddle刻画成Nehari流形上的局部极小，基于此，建立了对应的流形优化算法框架。在这个框架下，许多无约束优化算法和流形优化算法的策略都有望推广到鞍点计算中。然而，对于更高 Morse 指标的鞍点，其在Nehari流形上不再表现为局部极小。本文旨在建立高Morse指标鞍点在适当流形上的局部极小刻画，并据此发展计算高指标鞍点的流形优化方法。

%For a generic functional $E$ in Hilbert space $H$, the Nehari manifold is given by 
Let $E: H\to \mathbb{R}$ be a twice continuously Fr\'echet-differentiable functional on  an  infinite-dimensional real Hilbert space $H$. 
Its associated Nehari set is defined by
$$\mathcal{N} = \left\{u\in H\backslash\{0\}: \langle E'(u),u\rangle = 0\right\}.$$
Here, $E'(u)\in H^*$ denotes the Fr\'echet derivative of $E$ at $u$, and $\langle \cdot,\cdot \rangle$ denotes the duality pairing between $H^*$ and $H$. 
%Under suitable assumptions, $\mathcal{N}$ is a $C^1$ submanifold of $H$ with codimension one. 
If $G(u)=\langle E'(u), u \rangle$ satisfies $G'(u)\not \equiv0$ for every $u\in\mathcal{N}$, then $\mathcal{N}$ is a $C^1$ submanifold of $H$ of codimension one. 
%Clearly, the local minimizer of $E$ on $\mathcal{N}$ should not be a saddle point with $\mathrm{MI} > 1$. 
At a nonzero $k$-saddle $u_*\in\mathcal{N}$, with $k>1$, the tangent space ${T}_{u_*}\mathcal{N}$ retains at least $k-1$ independent negative-curvature directions. 
Hence, $u_*$ cannot be a local minimizer of $E$ restricted to $\mathcal{N}$. 
%To establish the local minimization characterization of a saddle point with higher MI, a natural idea is to impose additional constraints and seek a submanifold of $\mathcal N$. 
To obtain a local minimization formulation for $k$-saddles, we supplement the Nehari condition with $k-1$ additional constraints associated with a suitably chosen $(k-1)$-dimensional subspace $L$. 
%According to the definition, the second Fr\'echet derivative of $E$ at a $k$-saddle is negative definite on some $k$-dimensional subspace. 
 Suppose that, at a target $k$-saddle $u_*\notin L$, the Hessian $E''(u_*)$ is negative definite on the $k$-dimensional subspace $U_*={\rm span}\{u_*\}\oplus L$. 
Then $u_*$ is a strict local maximizer of $E$ restricted to $U_*$.
% If the $k$-saddle point belongs to that negative definite subspace, then it  should be a strict local maximizer of the functional  on  that subspace. 
%Hence, this saddle point is a strict local maximizer of the functional on the affine subspace obtained by translating the negative definite subspace to pass through it.     
%This property motivates the choice of additional constraints: for a suitably chosen $(k-1)$-dimensional subspace $L$, require $u\notin L$ to satisfy the first-order necessary conditions for a local maximum of $E$ restricted to $\mathbb Ru\oplus L$. 
The first-order necessary conditions for this fiberwise maximization motivate the generalized Nehari set 
    \begin{align}\label{eq:generalized Nehari manifold}
    	\mathcal{M} = \left\{u\in H\backslash L: \langle E'(u),u \rangle = 0 \text{ and } \langle E'(u),\phi \rangle =0 \text{ for all } \phi \in L \right\}.
    \end{align}
The set $\mathcal{M}$ extends the standard Nehari set $\mathcal{N}$, which is recovered when $L = \{0\}$. 
The generalized Nehari approach has been used in critical point theory to study ground-state solutions of indefinite variational problems~\cite{pankov2005periodic,SZULKIN2009,de2017generalized,XU2025}. 
For the elliptic problem~\eqref{eq:perio_schro}, a natural choice is $L=H^-\oplus H^0$, where $H^-$ and $H^0$ are the negative and zero spectral subspaces of $-\Delta-\lambda I$, respectively. 
%The ground-state characterization on $\mathcal{M}$ and the associated Morse-index result for problem~\eqref{eq:perio_schro} are established in Section \ref{sec:indefi_var_pro}. 
Related constraint structures also arise in numerical methods for computing saddle points. 
    % Clearly, $L$ does not contain any nontrivial solutions and the second-Fr\'echet derivative of $E$ at every non-trivial critical point is negative-definite in $L$. 
%{\color{blue}Under suitable assumptions, the minimum of $E$ over $\mathcal{M}$ is attained, and the resulting minimizers are nontrivial critical points with Morse index $\mathrm{MI} = \dim (L)+1$.{\color{red}(existing results?)\cite{}}}
%In addition, the set $\mathcal{M}$ also arises in numerical methods. 
%The generalized Nehari set $\mathcal{M}$ also arises in numerical saddle-point methods. 
In particular, the local min-orthogonal method~\cite{Zhou-LOM-2004,Zhou-LOM-2022} employs an orthogonal-selection map $\mathfrak p:S_{L^{\perp}}\to H$, where 
\[S_{L^{\perp}}= \{v\in L^{\perp}:\|v\|_H=1\}.\]
For each $v\in S_{L^\perp}$, the point $\mathfrak p(v)$ is a critical point of $E$ restricted to  $\mathbb{R}v \oplus L$. 
The method seeks saddle points through local minimization of the reduced functional $v\mapsto E(\mathfrak p(v))$ on $S_{L^\perp}$. 
The points selected by $\mathfrak p$ form the image set \[\mathcal{M}_{\mathfrak p} = \{\mathfrak p(v): v\in  S_{L^{\perp}}\}.\] 
%where $p$ is the mapping that maps every $u \in S_{L^{\perp}} = \{u\in L^{\perp}:\|u\|_H=1\}$ to the critical point of $E$ restricted to the subspace spanned by $L$ and $u$. 
If $\mathfrak p(v) \notin L$ for every $v \in S_{L^{\perp}}$, the stationarity of $E$ at $\mathfrak p(v)$ along  $\mathbb{R}v \oplus L$ implies that $\mathcal{M}_{\mathfrak p}\subseteq\mathcal{M}$. 
%These studies have revealed a close connection between the generalized Nehari set $\mathcal{M}$ and $k$-saddles. 
 This inclusion identifies a common constraint structure underlying the selection-based formulation and the generalized Nehari set.  %% 陈兆兴：这句话是什么意思呢？
 It motivates our investigation of the geometry of $\mathcal{M}$ and the conditions under which it supports a direct manifold optimization formulation for computing $k$-saddles. 
Developing a direct manifold optimization formulation on $\mathcal{M}$ requires establishing its regularity and natural-constraint property, identifying a local minimization characterization compatible with the prescribed Morse index, and analyzing the convergence of the resulting algorithms. 

In this paper, based on the generalized Nehari set $\mathcal{M}$, we develop a generalized Nehari manifold optimization method (GNMOM) for computing nondegenerate $k$-saddles $(k \geq 1)$. 
The main contributions are as follows:

$(i)$ {\bf Variational characterization for $k$-saddles.} %Under suitable assumptions on $E$ and $L$, we establish a local minimization characterization of nondegenerate $k$-saddles on $\mathcal{M}$, providing a constrained minimization formulation for their computation. 
For a class of nonlinear functionals on Hilbert spaces, under suitable assumptions, we characterize nondegenerate $k$-saddles as local minimizers on the associated set $\mathcal{M}$ \eqref{eq:generalized Nehari manifold}, which we prove to be a closed $C^1$ submanifold of $H$, called the generalized Nehari manifold. This characterization provides a variational foundation for extending Nehari manifold optimization from 1-saddles to $k$-saddles. 

$(ii)$ {\bf Algorithm development and convergence analysis.} 
We develop a Riemannian optimization framework on the generalized Nehari manifold $\mathcal{M}$, and propose a nonmonotone Riemannian steepest-descent algorithm, specifying retractions, tangential descent directions and step-size rules. 
The corresponding global convergence  is  established under the stated assumptions. 
Moreover, under additional local assumptions, we also establish the local $R$-linear convergence rate near a nondegenerate target saddle point. 
The local analysis also yields a convergence-rate guarantee for NMOM as the $k=1$ special case, supplementing its existing global convergence theory. 

$(iii)$ {\bf Application to indefinite elliptic problems.} 
%We verify the assumptions required by the proposed framework for the indefinite semilinear elliptic problem~\eqref{eq:perio_schro} and investigate ground states with high Morse index numerically. 
We apply the framework to ground-state computations for semilinear elliptic equations with indefinite variational structure. Basic assumptions are verified to theoretically guarantee the feasibility of our algorithm. 
Numerical experiments support the convergence analysis and show agreement with the predicted Morse index. 
We further explore the computation of multiple 
% positive and sign-changing 
solutions through subspace selection and different initializations.

The remainder of this paper is organized as follows. 
Section~\ref{sec:gen_Ne_Man} establishes the geometric properties of $\mathcal{M}$ and the local minimization characterization of $k$-saddles. 
Section~\ref{sec:alg} introduces the Riemannian optimization framework on $\mathcal{M}$. 
Section~\ref{sec:convergence} establishes the global convergence and local $R$-linear convergence of the proposed algorithm. 
Section~\ref{sec:indefi_var_pro} specializes the framework to the indefinite semilinear elliptic problem~\eqref{eq:perio_schro}.
Section~\ref{sec:numerical result} reports the numerical results, and Section~\ref{sec:conclusion} concludes the paper.

{\bf  Notations.} Throughout this paper, the inner product and induced norm in $H$ are denoted by $(\cdot,\cdot)_H$ and $\|\cdot\|_H$. Let $\phi_1,\phi_2,\cdots,\phi_{k-1}\in H$ be a basis of $L$, i.e., $L = \operatorname{span}\{\phi_1,\phi_2,\cdots,\phi_{k-1}\}$. In particular, $L=\{0\}$ when $k=1$. For $u\in H\setminus L$, define the positive fiber
\[[L,u] = \{tu+\phi, t>0, \phi \in L\}.\] 
%denotes the  half subspace.	
For each $u\in H$, write $u = u_{L} + u_{L^{\perp}}$, where $u_{L} \in L$ and $u_{L^\perp} \in L^{\perp}$ are its orthogonal projections with respect to $(\cdot,\cdot)_H$. 
%Given the orthogonal decomposition $H = L^{\perp}\oplus L$, for every $u\in H$, $u_{L}$ and $u_{L^\perp}$ denote the projection of $u$ into $L$ and $L^{\perp}$, respectively, i.e.
%\[u = u_{L} + u_{L^{\perp}}, \quad u_{L^\perp} \in L^{\perp}, \, u_{L} \in L.\]
For $F\in C^1(H,\mathbb{R})$, denote by $\nabla F(u)\in H$ the $H$-gradient at $u\in H$, i.e.,
\[ (\nabla F(u),v)_H=\langle F'(u), v\rangle, \quad \forall\; v \in H. \]
By the Riesz representation theorem, $\nabla F(u)$ is uniquely defined and satisfies $\|\nabla F(u)\|_H=\|F'(u)\|_{H^*}$. 
We regard $E''(u)$ as a bounded linear operator from $H$ to $H^*$, with its action represented by the associated symmetric bilinear form: $E''(u)[w,v]=\langle E''(u)w,v\rangle$. 
   
%   Specificaly,  we discuss the implementation of this method to compute the high-MIs solutions of definite and indefinite nonlinear equations. 

   %% 开始介绍广义Nehari流形与LMM中的解子流形。然后介绍我们本文的工作。
	
\section{Variational  characterization of \texorpdfstring{$k$}{k}-saddles on \texorpdfstring{$\mathcal{M}$}{M}}\label{sec:gen_Ne_Man}

In this section, we first establish conditions under which the generalized Nehari set $\mathcal{M}$ is a closed $C^1$ submanifold of $H$ of codimension $k$. %, which is called the generalized Nehari manifold,  under certain conditions. 
Then we show that nondegenerate $k$-saddles in $H\setminus L$ are strict local minimizers of $E$ restricted to $\mathcal{M}$~\eqref{eq:generalized Nehari manifold}. 

Motivated by assumptions used in generalized Nehari approaches~\cite{pankov2005periodic,2010Themethod}, we impose the following assumptions on $E$ for the prescribed subspace $L$.

%\\[10pt]
%\parbox[l]{.06\textwidth}{\hypertarget{H}{\rm($\mathbf{H}$)}} \parbox[c]{.93\textwidth}
%	{$E \in C^2(H,\mathbb{R})$ satisfies that, for each $\omega \in H \backslash L$, the functional $E(\omega)$ admits nontrival critical points $\hat{m}(\omega)$ in $[L,\omega] = \{t\omega+\phi: t\in \mathbb{R}^{+}, \phi \in L\}$. Additionally, the restriction of $ E''(\hat{m}(\omega))$ to $[L,\omega]$ is negative definite for all $\omega \in H\backslash L$ and $dist(\hat{m}(\omega),L)\geq \sigma_0>0$ for some constant $\sigma_0>0$ independent of $\omega$.}
%	\\[10pt]
	\begin{itemize}
%		\item[(A1)] for each $w \in H\backslash L$, there exists a unique nontrivial critical point $\hat{m}(w)$ of $E$ on $[L,w]$, which is a strict maximum point and $\hat{m}(w) \in \mathcal{M}$.
		\item[(A1)] $E \in C^{2}(H,\mathbb{R})$, and for every $w \in H\backslash L$, $E$ restricted to $[L,w]$ has a unique critical point, denoted by $\hat{m}(w)$.
		\item[(A2)] For every $u \in \mathcal{M}$, $E''(u)[v,v]<0$ for every nonzero $v\in\mathbb{R}u\oplus L$, that is 
		\[\langle E''(u)(tu+\phi),tu+\phi  \rangle <0,\;\; \forall\; u \in \mathcal{M},\;\; \phi \in L,\;\; t\in \mathbb{R},\;\; tu+\phi \not \equiv0. \]
%		\item[(A3)]  $E$ is bounded from below on $\mathcal{M}$, and {\color{red}$E(u) \geq E(0)$} for all $u\in \mathcal{M}$;
		\item[(A3)] There exist constants $\sigma_0 >0$ and $\tilde{\sigma}_0 \in \mathbb{R}$ such that $\|u_{L^{\perp}}\|_H \geq \sigma_0$ and $ E(u) \geq \tilde{\sigma}_0$ for all $u \in \mathcal{M}$. 
	\end{itemize}
\begin{remark}
These assumptions extend the 1-saddle framework of~\cite{CLXY2025SISC} to a prescribed finite-dimensional support space $L$. 
They are verified for the indefinite elliptic problem in Section~\ref{sec:indefi_var_pro}. 
In particular, when $L=\{0\}$, the energy lower bound in (A3) follows from (A1)-(A2), with $\tilde{\sigma}_0=E(0)$, and the assumptions reduce to the 1-saddle setting of~\cite{CLXY2025SISC}. 
Indeed, for $u\in\mathcal{M}$, uniqueness of the critical point of $t\mapsto E(tu)$, together with (A2), implies that this function is strictly increasing on $(0,1)$, and hence $E(u)>E(0)$. 
\end{remark}
\begin{remark} 
For every $w \in H \backslash L$, $\hat{m}(w)$ is a critical point of $E$ restricted to $[L,w]$ and therefore satisfies the constraints defining $\mathcal{M}$. 
Hence, $\hat{m}(w) \in \mathcal{M}$.
Conversely, every $u\in\mathcal{M}$ is a critical point of $E$ restricted to $[L,u]$. 
Uniqueness in (A1) then implies $\hat{m}(u)=u$. 
Consequently, $\mathcal{M} = \{\hat{m}(w): w \in H \backslash L\}$. 
Define the mapping $Q : H \to \mathbb{R}^{k \times k} $ by
\begin{align}\label{eq:Q_u}
    Q(u) = \left(\begin{matrix}
	\langle E''(u)u,u \rangle &\langle E''(u)\phi_1, u \rangle  &\cdots &\langle E''(u)\phi_{k-1}, u \rangle \\
	\langle E''(u)u, \phi_1 \rangle &\langle E''(u)\phi_1, \phi_1 \rangle &\cdots & \langle E''(u)\phi_{k-1}, \phi_1 \rangle\\
	\vdots & \vdots & \vdots & \vdots \\
	\langle E''(u)u, \phi_{k-1} \rangle &\langle E''(u)\phi_1, \phi_{k-1} \rangle &\cdots & \langle E''(u)\phi_{k-1}, \phi_{k-1} \rangle
	\end{matrix}\right),\quad u\in H.
\end{align}
Since $E \in C^{2}(H,\mathbb{R})$, $Q(u)$ is symmetric. 
For $u \in \mathcal{M}$, the defining constraints imply that $E'(u)$ vanishes on $\mathbb{R}u\oplus L$. 
In addition, (A2) and the linear independence of $u,\;\phi_1,\ldots,\phi_{k-1}$ imply that $Q(u)$ is negative definite. 
%By definition, $u\notin L$ and $u$ is stationary along $\mathbb{R}u\oplus L$. 
Consequently,  $u$ is a strict local maximizer of $E$ on $[L,u]$.

    \end{remark}

For $u \in H$, define 
$$
 G_0(u) = \langle E'(u),u\rangle ,\;\;  G_i(u) = \langle E'(u),\phi_i\rangle, \;\;i=1,2,\cdots, k-1,
$$ and denote
$$\mathbf{G}(u) = (G_0(u), G_1(u),\cdots,G_{k-1}(u))^T, \quad \nabla \mathbf{G}(u) = (\nabla G_0(u), \nabla G_1(u),\cdots, \nabla G_{k-1}(u))^T. $$
The generalized Nehari set \eqref{eq:generalized Nehari manifold} can therefore be written as 
 \begin{align}
 \mathcal{M} = \{u\in H\backslash L: \mathbf{G}(u) = 0\}.
 \end{align} 
Differentiating the constraint functions and using the defining equations of $\mathcal{M}$, namely $\langle E'(u),u\rangle = \langle E'(u),\phi_i \rangle = 0, i=1,2,\cdots,k-1$, we obtain the following identities for $u \in \mathcal{M}$. 
 \begin{align}
 &\langle G_0'(u),u \rangle = \langle E''(u)u,u \rangle + \langle E'(u),u\rangle = \langle E''(u)u,u \rangle  ,   \label{eq:G_01'} \\
 &\langle G_0'(u), \phi_j\rangle = \langle E''(u)u,\phi_j \rangle
 + \langle E'(u), \phi_j \rangle = \langle E''(u)u,\phi_j \rangle , \label{eq:G_02'} \\
 &\langle G_i'(u),u \rangle = \langle E''(u)\phi_i, u \rangle, \quad %\label{eq:G_i1'} \\
 \langle G_i'(u), \phi_j\rangle = \langle E''(u)\phi_i, \phi_j \rangle, %\quad i,j =1,2,\cdots,k-1. 
 \label{eq:G_i2'}
 \end{align} 
for $i,j =1,2,\cdots,k-1$. 
These identities yield the following linear-independence result. 
\begin{lemma}\label{lem:nablaG_linear_indep}
Assume that $E \in C^{2}(H,\mathbb{R})$ and that (A2) holds. 
Then $\nabla G_0(u),\nabla G_1(u),\cdots,$ $\nabla G_{k-1}(u)$ are linearly independent for every $u\in \mathcal{M}$. 
Define the mapping 
$\mathcal{G}:H\to \mathbb{R}^{k\times k}$ by $\mathcal{G}(u) = \left((\nabla G_i(u),\nabla G_j(u)  )_H\right)_{i,j=0}^{k-1}$, the Gram matrix of the constraint gradients $\nabla G_i(u)$. 
Consequently, $\mathcal{G}(u)$ is positive definite for every $u\in \mathcal{M}$.
\end{lemma}
\begin{proof}
Fix $u\in \mathcal{M}$. 
Let $\boldsymbol{\alpha }= (\alpha_0, \alpha_1,\cdots,  \alpha_{k-1})^{\mathrm{T}} \in \mathbb{R}^k$ satisfy $\sum_{i=0}^{k-1}\alpha_i \nabla G_i(u) = 0$.  
Since $u\in \mathcal{M}$, identities \eqref{eq:G_01'}-\eqref{eq:G_i2'} hold. 
Taking the $H$-inner product with $u$ and $\phi_j, j=1,2,\cdots, {k-1}$, and using the symmetry of $Q(u)$ gives $Q(u) \boldsymbol{\alpha } = 0$.  
Since $Q(u)$ is invertible by (A2), $\boldsymbol{\alpha } = 0$. 
This proves the linear independence of the constraint gradients. 
Positive definiteness follows from $\boldsymbol{\alpha }^T\mathcal{G}(u)\boldsymbol{\alpha }=\|\sum_{i=0}^{k-1}\alpha_i\nabla G_i(u)\|_H^2>0$ for $\boldsymbol{\alpha }\ne0$.
\end{proof}

The preceding lemma establishes the regularity of the constraints. 
Together with the separation condition in (A3), it yields the following manifold result.

\begin{lemma}\label{lem:C^1 manifold}	
Under assumptions (A1)-(A3), $\mathcal{M}$ is a closed $C^1$ submanifold of $H$ {of codimension $k$.}
\end{lemma}
\begin{proof}
We first prove that $\mathcal{M}$ is closed in $H$. 
Let $u_n\in\mathcal{M}$ and suppose that $u_n\to u$ in $H$. 
Continuity of $\mathbf G$ gives $\mathbf G(u)=0$. 
Moreover, (A3) and continuity of the orthogonal projection onto $L^\perp$ imply that 
\[\|u_{L^\perp}\|_H
=\lim_{n\to\infty}\|(u_n)_{L^\perp}\|_H
\ge\sigma_0.\]
Thus $u\notin L$ and hence $u\in\mathcal{M}$.
%Under the assumption (A3), $\mathcal{M}$ is closed in $H$.

For each $u\in \mathcal{M}$, we define 
%the set 
\begin{align}\label{eq:M_X_u}
X_u := \left\{ \xi \in H:\ \left( \nabla G_i(u),\xi \right)_H = 0,\ i=0,1,\ldots,k-1\right\}.
\end{align}
By Lemma~\ref{lem:nablaG_linear_indep}, $X_u^\perp=\operatorname{span}\{\nabla G_i(u)\}_{i=0}^{k-1}$ has dimension $k$, so $X_u$ has codimension $k$ in $H$.  
For this fixed $u$, define the mapping $\psi:H\setminus L \to H$ by 
\begin{align}\label{eq:psi_u}
    \psi(v) =  v- u  +  \nabla \mathbf{G}(u)^T \mathcal{G}(u)^{-1} \mathbf{G}(v) -  \nabla \mathbf{G}(u)^T \mathcal{G}(u)^{-1} \langle \mathbf{G}'(u),v-u \rangle
    % \left( \begin{matrix}
% \langle G_0'(u),v\!-\!u \rangle \\
% \langle G_1'(u),v\!-\!u \rangle\\
% \vdots \\
% \langle G_{k-1}'(u),v\!-\!u \ran
% \end{matrix}\right),
\end{align}
where $\langle \mathbf{G}'(u),v-u \rangle$ denotes the vector whose $j$-th component is $\langle {G}_j'(u),v-u \rangle$.
Since $\mathbf{G}$ is $C^1$ and the Gram matrix at $u$ is invertible by Lemma~\ref{lem:nablaG_linear_indep}, $\psi$ is a $C^1$ mapping from $H\setminus L$ into $H$. 
Moreover, note $ \langle \mathbf{G}'(u),\nabla\mathbf{G}(u)^T\mathcal{G}(u)^{-1}\alpha\rangle=\alpha$, $\alpha\in \mathbb{R}^k$, which implies
$
    \langle \mathbf{G}'(u), \psi(v)\rangle = \mathbf{G}(v).
$
Hence,
\begin{align}\label{eq:M_bijection}
\psi(v) \in X_u \Longleftrightarrow  \langle \mathbf{G}'(u), \psi(v)\rangle =0\Longleftrightarrow  \mathbf{G}(v)=0\Longleftrightarrow v \in \mathcal{M}.
\end{align}
Furthermore, since $\psi(u)=0$ and $\psi'(u)=\mathrm{Id}$, the mapping $\psi$ is locally invertible at $u$. 
Therefore, there exist a neighborhood $U\subset H\setminus L$ of $u$ and a neighborhood $V\subset H$ of $0$ such that $\psi:U\to V$ is a $C^1$ diffeomorphism. 
Here, by Assumption (A3), the neighborhood $U$ can be chosen so that all its elements remain at a positive distance from $L$.
Using the orthogonal direct-sum decomposition
\[
H = X_u \oplus \operatorname{span}\{\nabla G_0(u),\nabla G_1(u),\ldots,\nabla G_{k-1}(u)\},
\]
we identify $H$ with the corresponding product space and choose an open subset $\widetilde V=V_1\times V_2$ of $V$, where $V_1\subset X_u$ and
$V_2\subset\operatorname{span}
\{\nabla G_0(u),\ldots,\nabla G_{k-1}(u)\}$
are open neighborhoods of $0$. 
Then $\widetilde{U}:=\psi^{-1}(\widetilde{V})$
is also an open neighborhood of $u$ in $H$, and $(\widetilde{U},\psi)$ gives a local chart of $H$ around $u$.
By~\eqref{eq:M_bijection}, we have
 $\psi(\tilde{U}\cap \mathcal{M}) = \psi(\tilde{U}) \cap X_u = V_1$. 
Thus the restriction
$\psi_1 = \psi |_{\tilde{U} \cap \mathcal{M}}$
is a bijection from $\widetilde{U}\cap \mathcal{M}$ onto $V_1$. 
Since $\psi$ is a $C^1$ diffeomorphism between $U$ and $V$, the charts
$\left(\widetilde{U}\cap \mathcal{M},\psi_1\right)$ for different $u \in \mathcal{M}$
define a $C^1$ atlas on $\mathcal{M}$; see~\cite[II, Lemma~2.1]{1995differential}. 
Since $X_u$ has codimension $k$ in $H$ and $\mathcal M$ is closed in $H$,  $\mathcal M$ is a closed $C^1$ submanifold of $H$ of codimension $k$.
\end{proof}
We equip each tangent space $T_u\mathcal{M}$ with the inner product inherited from $H$, namely $\langle \cdot, \cdot \rangle_u := (\cdot,\cdot)_H$. 
For each $C^1$ curve $\gamma(t)$ on $\mathcal{M}$ with $\gamma(0) = u \in \mathcal{M}$, the fact that $G_i(\gamma(t)) = 0$ yields that 
\begin{align}
0 =\left.\frac{d}{dt}\right|_{t=0} G_i(\gamma(t))  &= \langle G_i'(u),\gamma'(0) \rangle
= \left(\nabla G_i(u), \gamma'(0) \right)_H, i=0,1,\cdots,k-1,
\end{align} 
where $\gamma'(0)$ is called the {\em tangent vector} at $u$ and the $C^1$ curve $\gamma(t)$ is said to realize a tangent vector. 
% Conversely, for any $\xi\in X_u$, the curve
% $\gamma(t)=\psi^{-1}(t\xi)$ is well defined for sufficiently small
% $|t|$ and lies in $\mathcal M$ by (2.9). Since
% $\gamma(0)=u$ and $\gamma'(0)=\xi$, we obtain
% $X_u\subset T_u\mathcal M$. 
The {\em tangent space} at $u$ is the set of all tangent vectors at $u$, given by 
\begin{align}\label{eq:def_tang_spac}
T_u\mathcal{M} = \{\xi\in H: \left(\nabla G_i(u),\xi\right)_H = 0, i=0,1,\cdots,k-1 \}.
\end{align}
By \eqref{eq:def_tang_spac} and Lemma \ref{lem:nablaG_linear_indep}, the normal space to $\mathcal{M}$ at $u$ is given by  
\begin{align}\label{eq:normal space}
    (T_u\mathcal{M})^{\perp} = \operatorname{span}\{\nabla G_0(u), \nabla G_1(u), \cdots, \nabla G_{k-1}(u)\},
\end{align}
and has dimension $k$.  

\begin{lemma}\label{lem:tangent_cap_RuL}
   Under assumptions (A1)-(A3), for every $u\in \mathcal{M}$, we have
   \begin{align}\label{eq:tangent_cap_RuL}
       T_{u} \mathcal{M} \cap (\mathbb{R}u \oplus L) = \{0\}.
   \end{align} 
\end{lemma}
\begin{proof}
Let $v = \alpha_0 u +\sum_{j=1}^{k-1}\alpha_j \phi_j \in T_u\mathcal{M}$. 
By \eqref{eq:G_01'}-\eqref{eq:G_i2'} and \eqref{eq:def_tang_spac}, taking the $H$-inner products of $v$ with $\nabla G_i(u), (i=0,1,\cdots,k-1)$ gives 
$Q(u)\boldsymbol{\alpha} =0$, where $\boldsymbol{\alpha} = (\alpha_0,\alpha_1,\cdots,\alpha_{k-1})^T$. 
Assumption (A2) implies that $Q(u)$ is  invertible, so $\boldsymbol{\alpha} = 0$ and hence $v=0$. 
The proof is completed.
\end{proof}

Lemma \ref{lem:tangent_cap_RuL} implies that $u+\xi \notin L$ for all $u\in \mathcal{M}, \xi \in  T_u\mathcal{M}$. 
This property will be used in constructing the generalized Nehari retraction. 
Moreover, Lemma \ref{lem:tangent_cap_RuL} and ${\rm codim}(T_u\mathcal{M}) = k$ yield the direct-sum decomposition of $H$ by 
\[H = T_{u}\mathcal{M} \oplus \mathbb{R}u \oplus L , \quad \forall u\in \mathcal{M}, \]
which will be used in establishing the variational characterization of $k$-saddles.

\begin{definition}\label{def:Rie_grad}%[Riemannian gradient]
The {\bf Riemannian gradient} of $E|_{\mathcal{M}}$ at ${u}\in\mathcal{M}$, denoted by $\nabla_{\mathcal{M}} E({u})$, is defined as the unique element in the tangent space $T_{{u}} \mathcal{M}$  such that 
 \begin{align}\label{def:R-grad}
 (\nabla_{\mathcal{M}} E({u}),{\xi})_H=\langle E'({u}),{\xi} \rangle,\quad \forall\; {\xi}\in T_{{u}} \mathcal{M}. 
\end{align}
\end{definition} 
According to Definition~\ref{def:Rie_grad}, we have
%$\nabla_{\mathcal{M}} E(u)$ is the orthogonal projection of the $H$-gradient $\nabla E(u)$ to the tangent space $T_u \mathcal{M}$.
% , given by
	\[\nabla_{\mathcal{M}} E(u) = P_u(\nabla E(u)),\]
with $P_u:H\to T_{u} \mathcal{M}$ the orthogonal projector. More explicitly,
%As a result, the Riemannian gradient of $E$ at $u\in \mathcal{M}$ is given by
\begin{align}\label{eq:traditional projection}
\nabla_{\mathcal{M}}E(u) = \nabla E(u) - \nabla \mathbf{G}(u)^T
% \left( 
% \begin{matrix}
%     \nabla G_0(u)\\
%            \nabla G_1(u)\\
%            \vdots \\
%            \nabla G_n(u)        
% \end{matrix}
% \right) ^T 
\mathcal{G}(u)^{-1} \left(\nabla \mathbf{G}(u), \nabla E(u) \right)_H
% \left(
% \begin{matrix}
%     (\nabla G_0(u),\nabla E(u))\\
%     ((\nabla G_1(u),\nabla E(u))\\
%     \vdots \\
%     ((\nabla G_n(u),\nabla E(u))
% \end{matrix}
% \right)
\end{align}
where $\left(\nabla \mathbf{G}(u), \nabla E(u) \right)_H$ denotes the vector whose $j$-th element is the $H$-inner product $\left(\nabla {G}_j(u),\right.$ $ \left.\nabla E(u) \right)_H$. 

The following theorem establishes the variational characterization of $k$-saddles on $\mathcal{M}$. 
Specifically, Theorem \ref{thm:variational-characterization} (i) below shows that $\mathcal{M}$ is a natural constraint, which means that every critical point of $E|_\mathcal{M}$ is indeed a critical point of $E$ in $H \backslash L$. 
Hereafter, a critical point on $\mathcal{M}$ refers to a point on $\mathcal{M}$ at which the Riemannian gradient vanishes. 
We remark that a critical point $u \in H$ is called nondegenerate if $E''(u) : H \to H^*$ is bounded and invertible. 

\begin{theorem}\label{thm:variational-characterization}
Under assumptions (A1)-(A3), the following statements  hold:
\begin{enumerate}[(i)]
\item If $ u\in H\backslash L$, then $\nabla E(u)= 0$ if and only if $u\in \mathcal{M}$ and $\nabla_{\mathcal{M}} E(u) = 0$; 
\item Every local minimizer of $E$ on $\mathcal{M}$ is a critical point with $\mathrm{MI} = k$. 
If, in addition, it is nondegenerate, then it is a $k$-saddle;
\item { All nondegenerate $k$-saddles of $E$ in $H \backslash L$ are strict local minimizers of $E$ on $\mathcal{M}$}.
    \end{enumerate}
\end{theorem}
\begin{proof}
(i) If $E'(u)=0$ and $u\notin L$, then $u\in\mathcal{M}$ by definition, and \eqref{eq:traditional projection} gives $\nabla_{\mathcal{M}} E(u) = 0$. 
Next we proceed to prove the sufficiency. 
If $u\in \mathcal{M}$ and $\nabla_{\mathcal{M}}E(u) = 0$, as shown in \eqref{eq:traditional projection}, there exists $\boldsymbol{\alpha}= (\alpha_0,\alpha_1,\cdots,\alpha_{k-1})^T \in \mathbb{R}^{k}$ such that 
	\begin{align}\label{eq:for_sufficient}
	\nabla E(u) =  \nabla \mathbf{G}(u)^T \boldsymbol{\alpha}.
	\end{align}
Since $u\in \mathcal{M}$, taking the $H$-inner products with $u$ and $\phi_j, j=1,2,\cdots,k-1$, on both sides of equation~\eqref{eq:for_sufficient} yields $Q(u)\boldsymbol{\alpha} =0$. 
Assumption (A2) shows that $Q(u)$ is negative definite and then $\boldsymbol{\alpha} =0$. 
Therefore $\nabla E(u) =0$.

(ii) Let $u_*$ be a local minimizer of $E$ on $\mathcal{M}$, and $\xi \in T_{u_*}\mathcal{M}$ be a tangent vector at $u_*$ and $\gamma(t)$ be a $C^1$ curve on $\mathcal{M}$ realizing $\xi$, i.e., $\gamma(0)=u_*$ and $\gamma'(0) = \xi$. Since $u_*$ is a local minimizer of $E$ on $\mathcal{M}$, one has $\nabla_{\mathcal{M}}E(u_*) = 0$. Thus $E'(u_*) = 0$ by the assertion (i). Performing Taylor expansion of $E$ at $u_*$ results in
	\begin{align}\label{Taylor expansion of E}
	E(\gamma(t)) = E(u_*) 
	+\frac{1}{2}\left\langle E''(u_*)(\gamma(t)-u_*),\gamma(t)-u_*\right\rangle + o\left(\|\gamma(t)-u_*\|_H^2\right).
	\end{align} 
The fact that $\gamma(t)$ is $C^1$ leads to $\gamma(t) = u_* + t\xi +o(t)$, %$\|\xi\|_H)$, 
then \eqref{Taylor expansion of E} is reduced as
	\begin{align}\label{Taylor expansion of E 2}
	E(\gamma(t)) & =  E(u_*) + \frac{t^2}{2}\left\langle E''(u_*)\xi,\xi\right\rangle + o\left(t^2\right),\quad t\to 0.%\|\xi\|_H^2\right).
	\end{align}
Note that $E(\gamma(t)) \geq E(u_*)$ for sufficiently small $|t|$ by the local minimality of $u_*$. % minimizing $E$ on $\mathcal{M}$. 
Subtracting $E(u_*)$, dividing by $t^2$, and letting $t\to 0$, one obtains $\langle E''(u_*)\xi,\xi\rangle \geq 0$. 
Thus the quadratic form associated with $E''(u_*)$ is nonnegative on $T_{u_*}\mathcal{M}$.   
Since $T_{u_*}\mathcal{M}$ has codimension $k$ in $H$, every $k+1$-dimensional subspace of $H$ intersects $T_{u_*}\mathcal{M}$ nontrivially. 
Since $E''(u_*)$ is nonnegative on $T_{u_*}\mathcal{M}$, it cannot be negative definite on any such subspace. 
Hence, by the definition of the Morse index, $\mathrm{MI}(u_*)\leq k$. 
On the other hand, Assumption (A2) states that $E''(u_*)$ is negative definite in the $k$-dimensional subspace $\mathbb{R}u_* \oplus L$. 
Hence, $\mathrm{MI}(u_*) \geq k$. 
In conclusion, $\mathrm{MI}(u_*) =k$. 

(iii) Let $u_0\in H\backslash L$ be a nondegenerate $k$-saddle of $E$ in $H$. 
Then $u_0\in \mathcal{M}$. 
 We first prove that there exists a constant $C>0$ such that \begin{align}\label{eq:desired_nondegen}
        \langle E''(u_0)\xi,\xi\rangle \geq C \|\xi\|_H^2, \quad \forall\; \xi \in T_{u_0} \mathcal{M}. 
    \end{align}
Since $E'(u_0)=0$, \eqref{eq:def_tang_spac} and the derivatives of the constraint
functions imply that
\[
\langle E''(u_0)\xi,u_0\rangle=0,\qquad
\langle E''(u_0)\xi,\phi_i\rangle=0,
\quad i=1,\ldots,k-1,
\]
for every $\xi\in T_{u_0}\mathcal M$. Hence
$\langle E''(u_0)\xi,w\rangle=0$ for all
$w\in\mathbb Ru_0\oplus L$. 
This immediately gives 
    \[\langle E''(u_0)( w +t\xi),(w +t\xi) \rangle  = \langle E''(u_0)w,w\rangle + t^2 \langle E''(u_0)\xi,\xi\rangle, \quad \forall \; t \in \mathbb{R}.\]
If $\langle E''(u_0)\xi,\xi\rangle <0$ for some $\xi\in T_{u_0}\mathcal M$, then $(\mathbb{R}u_0\oplus L)\oplus\mathbb{R}\xi$ would be a $(k+1)$-dimensional negative-definite subspace, a contradiction.
Recall that  $H = T_{u_0}\mathcal{M} \oplus (\mathbb{R} u_0 \oplus L)$, which is obtained from Lemma~\ref{lem:tangent_cap_RuL}. 
For all $v \in H$, consider the  decomposition $v = \eta + w$, where $\eta \in T_{u_0}\mathcal{M}$ and $w \in \mathbb{R}u_0 \oplus L$. 
Applying the Cauchy–Schwarz inequality
we have 
    \begin{align}\label{eq:nondegen 1}
        \left| \langle E''(u_0)\xi, v\rangle \right|^2 =  \left| \langle E''(u_0)\xi, \eta\rangle \right|^2 \leq \langle E''(u_0)\xi, \xi\rangle \langle E''(u_0)\eta, \eta\rangle \leq \langle E''(u_0)\xi, \xi\rangle \|E''(u_0)\| \|\eta\|_H^2. 
    \end{align}
Here and throughout, $\|E''(u_0)\|:=\|E''(u_0)\|_{\mathcal L(H,H^*)}=\sup_{\|v\|_H=1}\|E''(u_0)v\|_{H^*}
$ denotes the operator norm of $E''(u_0): H\to H^*$. 
By (A2), $E''(u_0)$ is negative definite on the finite dimensional space $\mathbb{R}u_0 \oplus L$. 
There is therefore a constant $\tilde{c}_1>0$ such that $-\langle E''(u_0)w, w\rangle \geq \tilde{c}_1 \|w\|_H^2$. 
If $w \not \equiv0$, using this bound and the decomposition of $v$, we find that
    \begin{align*}
        \|w\|_H \leq -\frac{ \langle E''(u_0)w, w\rangle}{\tilde{c}_1\|w\|_H} = -\frac{ \langle E''(u_0)w, v\rangle}{\tilde{c}_1\|w\|_H} \leq \frac{1}{\tilde{c}_1}\|E''(u_0)\|\|v\|_H.
    \end{align*}
Setting $c_1 = 1+ \|E''(u_0)\|/{\tilde{c}_1}$, we  obtain $\|\eta\|_H \leq \|w\|_H + \|v\|_H \leq c_1 \|v\|_H$. 
If $w = 0$, it is immediate. Substituting this estimate into  \eqref{eq:nondegen 1} and taking the supremum over $\|v\|_H=1$ yield 
    \begin{align}\label{eq:nondegen 2}
         \| E''(u_0)\xi\|_{H^*}^2 \leq c_1^2 \langle E''(u_0)\xi, \xi\rangle \|E''(u_0)\| . 
    \end{align}
Noting that $E''(u_0)$ is bounded and invertible, there exists a constant $c_2>0$ such that 
    \begin{align}\label{eq:nondegen 3}
        \|E''(u_0)\xi \|_{H^*} \geq  c_2\|\xi\|_H , \quad \forall \;\xi \in T_{u_0}\mathcal{M}.
    \end{align}
Combining~\eqref{eq:nondegen 2} and ~\eqref{eq:nondegen 3},   the desired estimate~\eqref{eq:desired_nondegen} is proved with $C = {c_2^2}/({c_1^2\|E''(u_0)\|})$.
   
We now show that $u_0$ is a strict local minimizer of $E$ on $\mathcal{M}$.
Choose a local parametrization in a neighborhood $U\subset\mathcal{M}$ of $u_0$ given by $(V,\varphi)$, where $V\subset T_{u_0}\mathcal{M}$ is a neighbourhood of $0\in T_{u_0}\mathcal{M}$ and $\varphi:V\to U$ is a $C^1$ diffeomorphism with $\varphi(0)=u_0$ and $\varphi'(0) \xi= \xi$ for all $\xi\in T_{u_0}\mathcal{M}$.  
For each $w\in U\backslash\{u_0\}$, there is a unique $\xi\in V\backslash\{0\}$ such that $w=\varphi(\xi)=\varphi(0)+ \varphi'(0)\xi + o(\|\xi\|_H)=u_0+\xi+o(\|\xi\|_H)$.
Applying the Taylor expansion of $E$ at $u_0$, one obtains
	\begin{align*}
	E(w)
	&= E(u_0)+\frac{1}{2}\left\langle E''(u_0)(w-u_0),w-u_0\right\rangle + o\left(\|w-u_0\|_H^2\right) \\
	&= E(u_0)+\frac{1}{2}\left\langle E''(u_0)\xi,\xi\right\rangle + o\left(\|\xi\|_H^2\right).
	\end{align*} 
By \eqref{eq:desired_nondegen} and the above expansion, $E(w)-E(u_0)\geq \frac14 C\|\xi\|_H^2>0$ for $w\not \equiv u_0$ sufficiently close to $u_0$. 
Consequently, $u_0$ is a strict local minimizer of $E$ on $\mathcal{M}$. 
% If $\dim H>k$, 
Since $H$ is infinite-dimensional, the tangent space $T_{u_0}\mathcal M$ is nontrivial.
Thus \eqref{eq:desired_nondegen} and (A2) provide positive and negative Hessian
directions, respectively. 
Consequently, $u_0$ is a saddle point.
This also proves the last assertion in (ii).
The proof is completed.
	
\end{proof}

Next, we will prove the existence of a  global minimizer of $E$ on $\mathcal{M}$ under the Palais–Smale (P.S.) condition on $\mathcal{M}$. 
Inspired by the critical point theory \cite{1974On,PS1964BAMS,Rabinowitz1986}, %to achieve this goal, 
we introduce the following concept for the {\em P.S. condition on} $\mathcal{M}$. 
This condition will also be used in the global convergence analysis in Section~\ref{sec:convergence}.

\begin{definition}[P.S. condition on  $\mathcal{M}$]
\label{P.S.condition_M}
%Under assumptions (A1)-(A3), 
A sequence $\left\{u_{n}\right\} \subset \mathcal{M}$ is called a {\em P.S. sequence} if $\left\{E\left(u_{n}\right)\right\}$ is bounded and $\|\nabla_{\mathcal{M}}E\left(u_{n}\right)\|_H \rightarrow 0$. 
$E$ is said to satisfy P.S. condition on $\mathcal{M}$, if every P.S. sequence on $\mathcal{M}$ has a convergent subsequence in the $H$-norm converging to a point of $\mathcal{M}$.
\end{definition}

Following the lines of the proof of Theorem~2.7 in \cite{CLXY2025SISC}, by applying Ekeland's variational principle, the existence of the global minimizer of $E$ on $\mathcal{M}$ can be established as below, which yields a critical point in $H\setminus L$ with Morse index $\operatorname{MI}=k$. 
\begin{theorem}\label{theorem 2.2}
Under assumptions (A1)-(A3), if $E$ %is bounded below on $\mathcal{M}$ and 
satisfies P.S. condition on $\mathcal{M}$, then there exists a critical point $u^* \in \mathcal{M}$ satisfying $E(u^*) = \inf_{u\in \mathcal{M}}E(u) $ and $E'(u^*) =0$. 
\end{theorem}

Theorem~\ref{thm:variational-characterization} shows that nondegenerate $k$-saddles in $H\setminus L$ are strict local minimizers of $E$ on $\mathcal{M}$. 
Moreover, Theorem~\ref{theorem 2.2} guarantees attainment of $\inf_\mathcal{M} E$ under P.S. condition. 
These results motivate the constrained minimization problem 
\[\min_{u\in \mathcal{M}} E(u),\]
for finding $k$-saddles. 
% a least-energy critical point in $H\setminus L$. 
They provide the mathematical justification of the generalized Nehari manifold optimization method (GNMOM), and provide a variational basis for developing Riemannian optimization algorithms on $\mathcal{M}$ to seek $k$-saddles.
% by solving 
% \[\min_{u\in \mathcal{M}} E(u).\]

\section{Generalized Nehari manifold optimization method (GNMOM)}\label{sec:alg}

Building on the variational characterization established in Section \ref{sec:gen_Ne_Man}, we develop the generalized Nehari manifold optimization method (GNMOM) that is a Riemannian optimization framework on $\mathcal{M}$ for seeking $k$-saddles through minimization of $E$ on $\mathcal{M}$ in this section. 
We first present the GNMOM framework on $\mathcal{M}$ and construct a $C^1$ retraction to enforce the constraints.  
Then we combine the negative Riemannian gradient direction with a nonmonotone line search to obtain the nm-RSD-$\mathcal{M}$ algorithm and establish its well-definedness and basic energy estimates.

\subsection{GNMOM framework on \texorpdfstring{$\mathcal{M}$}{M}}

To formulate the GNMOM framework on $\mathcal M$, we first introduce two basic ingredients: descent directions and retractions.

\begin{definition}[Descent direction]\label{def:des_direction}
	Under assumptions  (A1)-(A3), $\eta \in T_u\mathcal{M}$ is called a descent direction at $u$ if $(\nabla_{\mathcal{M}}E(u),\eta)_H<0$.
\end{definition}
\begin{definition}[Retraction]\label{def:retraction definition}
	Under assumptions  (A1)-(A3), a {\em retraction} on $\mathcal{M}$ is a $C^1$ mapping from $T\mathcal{M} = \bigcup_{u\in \mathcal{M}}\{(u,\xi)\left|\right. \xi \in T_u\mathcal{M}\}$ to $\mathcal{M}$ such that for all $u\in\mathcal{M}$, the restriction of $\mathcal{R}$ to the tangent space ${T_u\mathcal{M}}$, denoted as $\mathcal{R}_{u}=\mathcal{R}(u,\cdot)$,  satisfies (i) $\mathcal{R}_{u}\left(0\right)=\mathcal{R}(u,0)=u$; (ii) $\left.\frac{d}{dt}\mathcal{R}_u(t\eta)\right|_{t=0} = \eta$,  $\forall\;\eta\in T_u\mathcal{M}$.
	% \begin{enumerate}[(i)]
	% 	% \setlength{\itemsep}{1pt}
	% 	\item $\mathcal{R}_{u}\left(0\right)=\mathcal{R}(u,0)=u$; 
	% 	\item $\left.\frac{d}{dt}\mathcal{R}_u(t\eta)\right|_{t=0} = \eta$, \; $\forall\;\eta\in T_u\mathcal{M}$. 
	% 	% \item $\mathrm{D}\mathcal{R}_{u}\left(0\right)=\mathrm{Id}_{T_{u} \mathcal{N}}$, where $\mathrm{Id}_{T_u\mathcal{N}}$ denotes the identity operator on $T_u\mathcal{N}$. 
	% \end{enumerate}
\end{definition}
Here, the $C^1$ regularity of $\mathcal R$ means that there exist an open set $\Omega\subset H\times H$ containing $T\mathcal M$ and a $C^1$ mapping
$\widehat{\mathcal R}:\Omega\to H$ such that
$\widehat{\mathcal R}|_{T\mathcal M}=\mathcal R$. 
Definition \ref{def:retraction definition} follows the retraction definition adopted in NMOM~\cite{CLXY2025SISC}, with the underlying manifold extended from the standard Nehari manifold $\mathcal{N}$ to the generalized Nehari manifold $\mathcal{M}$. 
It implies that for each $\xi \in T_u \mathcal{M}$, the curve $\gamma(t)=\mathcal{R}_{u}(t\xi)$ lies in $\mathcal{M}$ and  satisfies $\gamma(0)=u$ and $\gamma'(0)=\xi$.  
As a result, for $|t|\|\xi\|$ sufficiently small, $\mathcal{R}_{u}(t\xi)$ is close to $u$ as $\mathcal{R}_{u}(t\xi) \approx u+t\xi$.

Inspired by NMOM, we consider the following update formula for GNMOM:  
\begin{align}\label{eq:update formular}
u_{n+1} = \mathcal{R}_{u_n}(\alpha_n \eta_n)
\end{align}
where $\alpha_n>0$ is the step-size, $\eta_n \in T_{u_n}\mathcal{M}$ is a descent direction in the sense of Definition \ref{def:des_direction}, and $\mathcal{R}$ is a retraction as defined in Definition~\ref{def:retraction definition}. 
The update formula ~\eqref{eq:update formular} and the retraction defined above lead to the general framework of GNMOM for computing $k$-saddles on $\mathcal{M}$ with main steps:
% in~\ref{alg:framework of GNMOM}. 
\begin{enumerate}[
    label=\bfseries Step \arabic*.,
    leftmargin=1.6cm,
    labelsep=0.4em,
    itemsep=1pt,
    parsep=0pt,
    topsep=0pt
]
\item Given $L = \text{span}\{\phi_1,\phi_2,\cdots,\phi_{k-1}\}$, initial guess $u_0 \in \mathcal{M}$, specified retraction $\mathcal{R}$, and a precision tolerance $\varepsilon_{\mathrm{tol}}>0$, set $n=0$. 
\item If $\|\nabla_{\mathcal{M}}E(u_n)\|_H < \varepsilon_{\mathrm{tol}}$ (or other criterion is satisfied), then stop; otherwise, go to \textbf{Step~3}.
\item Compute a descent direction $\eta_n \in T_{u_n} \mathcal{M}$ at $u_n$.
\item Find a step-size $\alpha_n>0$ by using a specified step-size search strategy. 
\item Compute $u_{n+1}$ by using the update formula~\eqref{eq:update formular}. 
\item Update $n:=n+1$ and return to \textbf{Step~2}.
\end{enumerate}

%  \begin{algorithm}[H]
%      \caption*{\bf General framework of GNMOM for computing $k$-saddles}
%      \label{alg:framework of GNMOM}
%      \begin{enumerate}[
%     label=\bfseries Step \arabic*.,
%     leftmargin=1.6cm,
%     labelsep=0.4em,
%     itemsep=1pt,
%     parsep=0pt,
%     topsep=0pt
% ]
     
% \item Given $L = \text{span}\{\phi_1,\phi_2,\cdots,\phi_{k-1}\}$, initial guess $u_0 \in \mathcal{M}$, specified retraction $\mathcal{R}$, and a precision tolerance $\varepsilon_{\mathrm{tol}}>0$, set $n=0$. 
% \item If $\|\nabla_{\mathcal{M}}E(u_n)\|_H < \varepsilon_{\mathrm{tol}}$ (or other criterion is satisfied), then stop; otherwise, go to \textbf{Step~3}.
% \item Compute a descent direction $\eta_n \in T_{u_n} \mathcal{M}$ at $u_n$.
% \item Find a step-size $\alpha_n>0$ by using a specified step-size search strategy. 
% \item Compute $u_{n+1}$ by using the update formula~\eqref{eq:update formular}. 
% \item Update $n:=n+1$ and return to \textbf{Step~2}.
% \end{enumerate}
% \end{algorithm}

When $L = \{0\}$, the framework of GNMOM %in~\ref{alg:framework of GNMOM} 
reduces to NMOM for computing 1-saddles. 
Therefore, the GNMOM can be regarded as a generalization of NMOM.
For a prescribed index $k$, choose a $(k-1)$-dimensional subspace $L$ for which assumptions (A1)–(A3) hold. 
%To compute $k$-saddles, $L$ should be the subspace spanned by $(k-1)$-linearly independent functions in $H$. 
In the following numerical tests, two choices of $L$ are considered: the subspace spanned by selected Dirichlet eigenfunctions of $-\Delta$ and the subspace spanned by previously computed critical points. 
% Many options of $L$ are available such as the subspace spanned by eigenfunctions and the  critical points which have been obtained. 

 \subsection{A generalized Nehari retraction on \texorpdfstring{$\mathcal{M}$}{M} }

In this subsection, we  construct a practical retraction, called the generalized Nehari retraction, using the geometry of $\mathcal{M}$.  

Note that for all $w \in H\backslash L$, $\hat{m}(w)$ defined in assumption (A1) is the unique nontrivial critical point of $E$ on $[L,w]$ and $\hat{m}(w) \in \mathcal{M}$. This means that there exists a unique $\boldsymbol{\rho}(w) = (\rho_0(w), \rho_1(w),\cdots,\rho_{k-1}(w))  \in (0,\infty) \times \mathbb{R}^{k-1}$ such that 
\begin{align}\label{eq:rho}
\hat{m}(w) = \rho_0(w)w +\sum_{i=1}^{k-1} \rho_i(w)\phi_i.
\end{align}                                                            
As proved in Lemma \ref{lem:Nehari retraction} below,  $\boldsymbol{\rho}$ is a $C^1$ mapping from $H\backslash L$ to $(0,\infty) \times \mathbb{R}^{k-1}$. Then a corresponding retraction is proposed.  
% The following lemma establishes this regularity and the corresponding retraction. 
\begin{lemma}\label{lem:Nehari retraction}
Under assumptions (A1)-(A3), the mapping $\hat{m}: H\setminus L\to\mathcal M$ defined in (A1) is $C^1$. 
Moreover, the mapping $\mathcal R:T\mathcal M\to\mathcal M$ defined by
	\begin{align}\label{Nehari retraction}
	\mathcal{R}_u(\xi)  = \hat{m}(u+\xi), \quad(u,\xi) \in T\mathcal{M}, 
	\end{align}
is a retraction on $\mathcal M$. 
\end{lemma}

\begin{proof}
Firstly, we prove that $\hat{m}$ is $C^1$ using the implicit function theorem. 
By \eqref{eq:rho}, it suffices to prove that $\boldsymbol{\rho}: H\backslash L\to(0,\infty)\times \mathbb{R}^{k-1}$ is $C^1$.
For $\mathbf{t} = (t_0,t_1,\cdots,t_{k-1}) \in (0,\infty) \times \mathbb{R}^{k-1}$, define $\mathcal{H}(w,\mathbf{t}) = {\bf G}(t_0w + \sum_{i=1}^{k-1} t_i\phi_i):(H \backslash L) \times ((0,\infty) \times \mathbb{R}^{k-1})\to \mathbb{R}^{k}$. 
Since $E\in C^2$, the mapping $\mathcal H$ is $C^1$. 
% on $(H \backslash L) \times ((0,\infty) \times \mathbb{R}^{k-1})$. 
Fix $w\in H\setminus L$. 
At $\mathbf t=\rho(w)$, we have
\(t_0w+\sum_{i=1}^{k-1}t_i\phi_i=\widehat m(w)\in\mathcal M, \) 
and hence $\mathcal{H}(w,\rho(w))=0$. 
A direct computation gives  
\[ \det\left( \left.\frac{\partial \mathcal H(w,\mathbf{t})}{\partial \mathbf{t}}\right|_{\mathbf{t}=\boldsymbol{\rho}(w)}\right) = \frac{1}{\rho_0(w)} \det \left( Q(\hat{m}(w))\right) \neq 0,\]
where the last inequality follows from $\rho_0(w)>0$ and (A2). 
The implicit function theorem, together with uniqueness in (A1), implies that $\boldsymbol{\rho}$ is $C^1$ in a neighborhood of $w$. 
Since $w\in H\setminus L$ was arbitrary, $\boldsymbol{\rho}$ is $C^1$ on $H\backslash L$, and \eqref{eq:rho} yields the same regularity for $\hat{m}$. 
For every $(u,\xi)\in T\mathcal M$, Lemma~\ref{lem:tangent_cap_RuL} gives
$u+\xi\notin L$. 
Hence \eqref{Nehari retraction} is well defined.
Moreover, $\mathcal R$ is the restriction of the $C^1$ mapping
$(u,\xi)\mapsto\widehat m(u+\xi)$ on the open set $\{(u,\xi)\in H\times H:u+\xi\notin L\}$, which contains $T\mathcal M$.
It remains to verify the two retraction conditions.

For $u\in\mathcal{M}$, we have $\hat{m}(u) = u$. 
Uniqueness of the representation in \eqref{eq:rho} therefore gives $\rho(u)=(1,0,\ldots,0)^T$, and hence $\mathcal R_u(0)=u$. 
To verify the second condition, fix $\xi\in T_u\mathcal M$.
By \eqref{eq:def_tang_spac}, $\mathbf G'(u)\xi=0$. 
Set $\mathbf{b}=(b_0,\ldots,b_{k-1})^T$, $b_j=\langle \rho_j'(u), \xi\rangle$, $j=0,\ldots,k-1$. 
Since $\mathbf{G}(\hat{m}(u+t\xi))$ = 0 for all $t \in \mathbb{R}$, 
differentiation at $t=0$ gives
\begin{align}\label{eq:dG_dt}
	0 = \left.\frac{d}{dt}\mathbf{G}\left(\hat{m}(u+t \xi)\right)\right|_{t=0} = \mathbf{G}'(u)\left(\xi+b_0u+\sum\limits_{j=1}^{k-1}b_j\phi_j\right) = \mathbf{G}'(u)\xi+
    Q(u) \mathbf{b} = Q(u) \mathbf{b}.
\end{align}
Since $Q(u)$ is nonsingular by (A2), \eqref{eq:dG_dt} implies ${\bf b}=0$. 
Consequently, using $\rho_0(u)=1$, we obtain % for all $\xi \in T_u\mathcal{M} $ there holds
	\begin{align*}
	\left. \frac{d}{dt} \mathcal{R}_u(t\xi) \right|_{t=0} &= \left. \frac{d}{dt} \left( \rho_0(u+t\xi)(u+t\xi) +\sum_{i=1}^{k-1}\rho_i(u+t\xi)\phi_i \right) \right|_{t=0}=b_0u+\rho_0(u)\xi+\sum_{j=1}^{k-1}b_j\phi_j=\xi.
	%&=\langle \rho_0'(u),\xi \rangle u +\rho_0(u)\xi + \sum_{i=1}^{k-1} \langle \rho_i'(u),\xi \rangle \phi_i\\
	%& = \xi.% \qquad \xi \in T_u\mathcal{M}.
	\end{align*}
	This completes the proof.	
\end{proof}
With the expression of $\hat{m}$ in \eqref{eq:rho}, evaluating $\mathcal{R}_u(\xi)$ reduces  to determining
the $k$ coefficients $\rho(u+\xi)$. 
By (A1), $\hat m(u+\xi)$ is the unique critical point of
$E$ restricted to $[L,u+\xi]$. 
Consequently, $\rho(u+\xi)$
is the unique solution
$\mathbf t\in(0,\infty)\times\mathbb R^{k-1}$
of the following stationarity system:
\begin{align*}%\label{eq:comp_N_retra}
&\frac{\partial}{\partial {t_j}}E\left(t_0(u+\xi)+\sum_{i=1}^{k-1}t_i \phi_i\right) =
\begin{cases} \left\langle E'\left(t_0(u+\xi)+\sum_{i=1}^{k-1}t_i \phi_i\right), u+\xi\right\rangle = 0,  \;\; j = 0\\
\left\langle E'\left(t_0(u+\xi)+\sum_{i=1}^{k-1} t_i \phi_i\right), \phi_j \right\rangle =0,  \quad\;\;\; j=1,2,\cdots, k-1.
% \\
% \quad \quad \quad \quad \quad \quad \quad \vdots \quad \quad \quad \quad, \\
% \langle E'\left(t_0(u+\xi)+\sum_{i=1}^{k-1}t_i \phi_i\right), \phi_{k-1}\rangle = 0.
\end{cases}
\end{align*}

\subsection{Nonmonotone RSD algorithm on \texorpdfstring{$\mathcal{M}$}{M}}
Motivated by~\cite{Hongchao2004A,CLXY2025SISC}, we 
combine the Riemannian steepest descent (RSD) direction on $\mathcal{M}$ with a nonmonotone line search. 
Specifically, we set $\eta_n = -\nabla_{\mathcal{M}}E(u_n)$, and choose $\alpha_n>0$ to satisfy 
\begin{align}\label{eq:nonmonotone rule}
 		E(\mathcal{R}_{u_n}(\alpha_n \eta_n)) \leqslant C_n + \sigma \alpha_n\left(\nabla_{\mathcal{M}} E(u_n),\eta_n\right)_H,
 		\end{align}
where $\sigma \in (0,1)$ is a prescribed parameter. 
The reference values $C_n$ are defined recursively by 
\begin{align}\label{eq:comp_Ck}
       \begin{cases}
            Q_0 = 1,\quad C_0 = E(u_0),  \\
           Q_{j+1} = \varrho Q_j +1,\quad C_{j+1} = \dfrac{\varrho Q_{j} C_{j}+E\left(u_{j+1}\right)}{Q_{j+1}}, \quad j=0,1,\cdots,n-1,
       \end{cases}
 		% Q_{n+1} = \varrho Q_n +1,\quad C_{n+1} = \frac{\varrho Q_{n} C_{n}+E\left(u_{n+1}\right)}{Q_{n+1}} 
\end{align} 
where $\varrho \in [0,1)$ is a prescribed parameter. 
The following lemma guarantees the existence of a step size satisfying~\eqref{eq:nonmonotone rule}. 
The proof is similar to that of Lemma 3.6 in~\cite{CLXY2025SISC} and is therefore omitted.

\begin{lemma}
Under assumptions (A1)-(A3), let %$u_0 \in \mathcal{M}$, $C_0 = E(u_0)$ and 
$\mathcal{R}$ be a retraction to $\mathcal{M}$. 
Suppose that $u_n\in\mathcal M$,
$C_n\ge E(u_n)$, and $\eta_n\in T_{u_n}\mathcal M$ satisfies $(\nabla_{\mathcal M}E(u_n),\eta_n)_H<0$.
%If $\nabla_{\mathcal{M}} E(u_n) \neq 0$ and $\eta_n \in T_{u_n}\mathcal{M}$ is a descent direction, $n=0,1,\cdots$, 
Then there exists $\alpha_n^A>0$ such that the nonmonotone step-size search rule~\eqref{eq:nonmonotone rule} holds for every $\alpha_n \in (0,\alpha_n^A)$. 
\end{lemma}
In practice, we use a backtracking strategy to find a step size satisfying~\eqref{eq:nonmonotone rule}. 
The resulting procedure is summarized in Algorithm~\ref{alg:1}. 
We next establish basic energy and summability estimates for Algorithm~\ref{alg:1}. 
Its global convergence and local R-linear convergence rate are analyzed in Section~\ref{sec:convergence}.  

\begin{algorithm}[!t]
    \caption{Nonmonotone RSD algorithm on $\mathcal{M}$ for seeking $k$-saddles}
     \label{alg:1}
     \begin{enumerate}[
    label=\bfseries Step \arabic*.,
    leftmargin=1.6cm,
    labelsep=0.4em,
    itemsep=1pt,
    parsep=0pt,
    topsep=0pt
]
     % [\bfseries Step 1.]
     % \vspace{-\topsep}
     % \setlength{\itemsep}{1pt}
     % \setlength{\parskip}{0pt}
     % \setlength{\parsep}{0pt}
     \item In addition to the initialization in {\bf Step 1} in the general framework of GNMOM, 
     %~\ref{alg:framework of GNMOM}, 
     choose $\beta,\;\sigma \in (0,1)$, $\varrho \in [0,1)$ and $0<\alpha_{\mathrm{min}}<\alpha_{\mathrm{max}}$. 
     Set $C_0=E(u_0)$ and $Q_0=1$. 
     \item If $\|\nabla_{\mathcal{M}} E(u_n)\|_H < \varepsilon_{\mathrm{tol}}$, stop; otherwise, proceed to \textbf{Step~3}. 
     \item Set the RSD direction on $\mathcal{M}$: $\eta_n = -\nabla_{\mathcal{M}} E(u_n)$. 
     % \end{enumerate}
     \item Determine the step size $\alpha_n$ using the nonmonotone line search. 
    % \begingroup
    % \setlength{\leftmarginii}{10cm}
     \begin{enumerate}[
    label=\bfseries Step 4-\arabic*.,
    leftmargin=1.2cm,
    labelsep=0.4em,
    itemsep=1pt,
    parsep=0pt,
    topsep=0pt
]
         \item For $n\geq 1$, compute $Q_n$ and $C_n$ according to~\eqref{eq:comp_Ck}.
         \item Choose an initial trial step-size $\alpha_n^0 \in [\alpha_{\mathrm{min}},\alpha_{\mathrm{max}}]$ and set $\alpha_n := \alpha_n^0$.
         \item If $\alpha_n$ satisfies~\eqref{eq:nonmonotone rule}, accept it and go to \textbf{Step~5}; otherwise, go to \textbf{Step~4-4}.
         \item Set $\alpha_n: = \beta \alpha_n$, and return to \textbf{Step~4-3}. 
     \end{enumerate} 
     \item Compute $u_{n+1}$ according to~\eqref{eq:update formular}.
     \item Set $n := n+1$ and return to \textbf{Step 2}. 
     \end{enumerate}
\end{algorithm}

\begin{lemma}\label{lem:seris convergence}
Under assumptions (A1)-(A3), let $\{u_n\}$ be a sequence generated by Algorithm~\ref{alg:1}. 
Then
	\begin{align}\label{eq:C_k-non-increa}
	E(u_n) \leq C_n \leq  C_{n-1} \leq E(u_0), \quad Q_{n-1} \leq Q_{n} \leq \frac{1}{1-\varrho}, \quad n\geq 1.  
	\end{align}
Furthermore, there exists $C_{\infty}\in\mathbb{R}$ such that 
	\begin{align}\label{eq:seris converge}
	\lim_{n\to \infty}E(u_n) = \lim_{n \to \infty}C_n = C_{\infty}, \text{ and }
	\sum_{n=0}^{\infty} \alpha_n \|\nabla_{\mathcal{M}}E(u_n)\|_H^2 <\infty.\end{align}
\end{lemma}
\begin{proof}
Since $\eta_{n-1} = -\nabla_{\mathcal{M}} E(u_{n-1})$, \eqref{eq:nonmonotone rule} shows that $E(u_{n})\leq C_{n-1}$. 
Moreover, by %the computation of $C_n$ in 
\eqref{eq:comp_Ck}, $C_{n}$ is a convex combination of $E(u_{n})$ and $C_{n-1}$. 
Consequently, 
$$E(u_{n}) \leq C_{n} \leq C_{n-1} \leq C_0 = E(u_0),\quad n\geq 1.$$
By (A3), $C_n\geq E(u_n)\geq \tilde{\sigma}_0$, so $\{C_n\}$ is bounded below. %states that $E(u)$ has a lower bound on $\mathcal{M}$.
Hence, $C_n\to C_{\infty}$ for some $C_{\infty}\in\mathbb{R}$. 
Moreover, \eqref{eq:comp_Ck} yields $Q_n=\sum_{j=0}^{n}\varrho^j\to Q_\infty:=1/(1-\varrho)$. 
%Since $0 \leq \varrho <1 $, $Q_{n} = 1+ \sum_{j=1}^{n}\varrho^j$ is non-decreasing and the  sequence $\{Q_n\}$ then converges to $1/(1-\varrho) :=Q_{\infty}$ as $n\to \infty$. 
Rearranging~\eqref{eq:comp_Ck} gives that $E(u_{n+1}) = Q_{n+1}C_{n+1} - \varrho Q_n C_n \to C_{\infty}$. 
This establishes \eqref{eq:C_k-non-increa} and the first assertion in \eqref{eq:seris converge}. 
It remains to prove the summability statement in \eqref{eq:seris converge}. 
Combining~\eqref{eq:nonmonotone rule}-\eqref{eq:comp_Ck} and applying the fact that $Q_{n+1}\le Q_\infty$, we obtain
\[ C_{n}-C_{n+1} = \frac{C_n-E(u_{n+1}) }{Q_{n+1}} \geq \frac{\sigma \alpha_n\|\nabla_{\mathcal{M}}E(u_n)\|_H^2}{Q_\infty}.\]
Utilizing $C_n\to C_{\infty}$ and $\sigma>0$, summing over $n\geq 0$ completes the proof. 
% one has 
% \[\sum_{n=0}^{\infty}\alpha_n \|\nabla_{\mathcal{M}}E(u_n)\|_H^2 \leq \frac{Q_\infty}{\sigma}\sum_{n=0}^{\infty}(C_n - C_{n+1}) =\frac{Q_\infty(C_0-C_\infty)}{\sigma}<\infty.\]
% Since $Q_{n+1}\le Q_\infty$ and $\sigma>0$, it follows that
% \[
% \sum_{n=0}^{\infty}
% \alpha_n\|\nabla_{\mathcal M}E(u_n)\|_H^2
% \le
% \frac{Q_\infty}{\sigma}(C_0-C_\infty)
% <
% \infty.
% \]
% This completes the proof. 
\end{proof}

\section{Convergence analysis}\label{sec:convergence}
In this section, global convergence results for Algorithm~\ref{alg:1} are established in subsection~\ref{subsec: global convergence}.  Moreover, the local R-linear convergence rates for energy values and iterates are obtained in subsection~\ref{subsec: linear convergence rate}. Throughout this section, for notational simplicity, we write $g_n := \nabla_{\mathcal{M}}E(u_n)$. 
For the convergence analysis, we disregard the numerical stopping criterion and consider an infinite sequence of iterates. 
If $g_n=0$ at some iteration, the algorithm terminates at a critical point.

\subsection{Global convergence}\label{subsec: global convergence}
Lemma~\ref{lem:seris convergence} states that $E(u_{n}) \leq C_n \leq C_0 = E(u_0)$. 
Thus the sequence $\{u_n\}$ generated from Algorithm~\ref{alg:1} is always contained in the sublevel set 
\begin{align}\label{eq:sublev}
\mathcal{E}_{u_0} = \{u\in \mathcal{M}:E(u) \leq E(u_0)\}.
\end{align}
In the convergence analysis, it suffices to consider the retraction at base points $u\in\mathcal{E}_{u_0}$.  
The global convergence of Algorithm~\ref{alg:1} is presented as follows.  
\begin{theorem}\label{theorem:convergence}
Under assumptions  (A1)-(A3), let $\{u_n \}\subset \mathcal{M}$ be the sequence generated by Algorithm~\ref{alg:1}. 
The following statements hold. 
	\begin{itemize}
		\item[(i)] Every strong accumulation point of $\{u_n\}$ is a critical point of $E$.
		\item[(ii)] If $E$ satisfies P.S. condition on $\mathcal{M}$ and the retraction satisfies 
		\begin{align}\label{eq:for retraction}
		\|\mathcal{R}_u(- \alpha \nabla_{\mathcal{M}}E(u)) - u\|_H \leq M_{\delta}\alpha\| \nabla_{\mathcal{M}}E(u)\|_H,\quad \forall\;  u\in \mathcal{E}_{u_0},\quad \alpha\geq 0, %\alpha\|\nabla_{\mathcal{M}}E(u)\|_H \leq \delta,
		\end{align}
        for some constants $\delta >0$ and $M_{\delta}>0$, with $\alpha\|\nabla_{\mathcal{M}}E(u)\|_H \leq \delta$, then $\{u_n\}$ possesses an accumulation point, i.e. there exists a subsequence of $\{u_n\}$ converging to a critical point $u_*$.
        \item[(iii)] In addition to (ii), if $u_*$ is an isolated critical point of $E$, %the whole sequence 
        $\{u_n\}$ converges to $u_*$. 
	\end{itemize} 
	\begin{proof}
(i) %We prove (i) by contradiction. 
Suppose, to the contrary, that a subsequence $\{u_n\}_{\mathcal{K}}$ converges to a noncritical point $u_*$ of $E$. 
Since $\mathcal M$ is closed, $u_*\in\mathcal M$. 
By the natural-constraint property and continuity, $g_n\to g_*:=\nabla_{\mathcal{M}}E(u_*) \not \equiv0$. 
Hence, \eqref{eq:seris converge} implies $\lim_{n\in \mathcal{K}, n\to \infty} \alpha_n = 0$. 
Since $\alpha_n^0\ge\alpha_{\min}>0$, backtracking occurs for all sufficiently large $n\in\mathcal K$, so the preceding trial step $\widetilde\alpha_n:=\alpha_n/\beta$ is rejected.
Together with $E(u_n)\le C_n$, this gives
\begin{align}\label{eq: contra_to_non_step}
		\frac{E\left(\mathcal{R}_{u_n}(-\tilde{\alpha}_n g_n)\right)   - E(u_n)}{\tilde{\alpha}_n} > -\sigma \|g_n\|_H^2,\quad n\in \mathcal{K}.
\end{align}
Let $\widehat{\mathcal R}$ be the $C^1$ extension of $\mathcal R$ to an open subset of $H\times H$ containing $T\mathcal M$, and set $\widehat E:=E\circ\widehat{\mathcal R}$. 
Since $\widehat{E}$ is $C^1$, $E\left(\mathcal{R}_{u_n}(-\tilde{\alpha}_n g_n)\right) = \widehat{E}(u_n,-\tilde{\alpha}_n g_n)$ and $E(u_n) = E(\mathcal{R}_{u_n}(0)) = \widehat{E}(u_n,0)$, the mean value theorem gives
$\bar\alpha_n\in(0,\widetilde\alpha_n)$ such that
\begin{align}\label{eq:mean value}
	\frac{E\left(\mathcal{R}_{u_n}(-\tilde{\alpha}_n g_n)\right)  - E(u_n)}{\tilde{\alpha}_n} =
	\frac{\widehat{E}(u_n,-\tilde{\alpha}_ng_n)-\widehat{E}(u_n,0) }{\tilde{\alpha}_n} 
	%\left.\frac{d}{d t}E(\mathcal{R}_{u_n}(-t\nabla_{\mathcal{M}}E(u_n)))\right|_{t=\bar{\alpha}_n}
	= - \langle \widehat{E}'_2(u_n, -\bar{\alpha}_n g_n), g_n\rangle.
	\end{align}
Here $\widehat{E}'_2$ denotes the Fr\'echet-differentiation of $\widehat{E}$ with respect to the second variable. 
Since $(u_n,-\bar\alpha_ng_n)\to(u_*,0)$ and $g_n\to g_*$, passing to the limit in \eqref{eq: contra_to_non_step}-\eqref{eq:mean value} and using the retraction property yields	
\[-\|g_*\|_H^2
=
-\langle\widehat{E}'_2(u_*,0),g_*\rangle
\ge
-\sigma\|g_*\|_H^2.\]
This is a contradiction to $g_*\ne0$ and $\sigma<1$, proving (i).  
		
(ii) %We now prove (ii). 
Lemma~\ref{lem:seris convergence} states that $\{E(u_n)\}$ is bounded. 
By P.S. condition on $\mathcal{M}$, it suffices to prove $\liminf_{n\to \infty}\|g_n\|_H = 0$. 
Suppose, to the contrary, that there exist $\varepsilon>0$ and $K\in \mathbb{N}$ such that $\|g_n\|_H \geq \varepsilon$ for all $n \geq K$. 
Since $\alpha_n\|g_n\|_H
\le\varepsilon^{-1}\alpha_n\|g_n\|_H^2$, $n\ge K$, Lemma~\ref{lem:seris convergence} yields  
\begin{align}\label{lem:alpha_g converge}
\sum_{n=1}^{\infty}\alpha_n \|g_n\|_H < \infty, \quad \lim_{n \to \infty} \alpha_n \|g_n\|_H = 0.
\end{align}
For sufficiently large $n$, $\alpha_n \|g_n\|_H  \leq \delta$, and~\eqref{eq:for retraction} gives 
\[\|u_{n+1} - u_n\|_H = \|\mathcal{R}_{u_n}(-\alpha_ng_n) - \mathcal{R}_{u_n}(0)\|_H \leq M_{\delta} \alpha_n \|g_n\|_H.\] 
Together with~\eqref{lem:alpha_g converge}, this implies 
\[\sum_{n=0}^{\infty}\|u_{n+1} - u_n\|_H < \infty.\]
Thus $\{u_n\}$ is a Cauchy sequence in $H$ and converges to some $\bar{u}\in\mathcal M$, since $\mathcal M$ is closed. 
By continuity, $\|\nabla_{\mathcal M}E( \bar{u})\|_H\ge\varepsilon$, contradicting (i). 
Therefore $\liminf_{n\to\infty}\|g_n\|_H=0$. 
Choose a subsequence along which the gradients tend to zero. 
The P.S. condition yields a further subsequence converging strongly in $H$, whose limit is a critical point by (i). 
This proves (ii). 

(iii)  %We prove that $u_n\to u_*$ in $H$ by contradiction. 
Suppose, to the contrary, that $u_n\not\to u_*$ in $H$. 
Then there exists $\delta_1>0$ such that $\|u_n-u_*\|_H>\delta_1$ for infinitely many $n$. 
Choose $r_*>0$ such that $u_*$ is the only critical point of $E$ in $B_{r_*}(u_*)$, and set
\[
\mathcal D
:=\{u\in H:\delta_3<\|u-u_*\|_H<\delta_2\},
\quad
0<\delta_3<\delta_2<\min\{\delta_1,r_*\},\quad
\mathcal I:=\{n\in\mathbb N:u_n\in\mathcal D\}.
\]
By Lemma~\ref{lem:seris convergence} and $\alpha_n\le\alpha_{\max}$,
$\sum_{n=0}^{\infty}\alpha_n\|g_n\|_H^2<\infty$, $\alpha_n\|g_n\|_H\to0$. 
Hence~\eqref{eq:for retraction} implies $\|u_{n+1}-u_n\|_H\to0$.
Since $u_*$ is an accumulation point, there are infinitely many
pairwise disjoint passages from $B_{\delta_3}(u_*)$
to $\{u:\|u-u_*\|_H>\delta_1\}$.
Once the increments are smaller than
$(\delta_2-\delta_3)/2$, each such passage contributes at least
$(\delta_2-\delta_3)/2$ to the sum of increments whose starting
points lie in $\mathcal D$.
Therefore, $\sum_{n\in\mathcal I}\|u_{n+1}-u_n\|_H=\infty$. 
For every $\varepsilon>0$ and all sufficiently large $N$, \eqref{eq:for retraction} gives
\[
\sum_{\substack{n\in\mathcal I,\ n\ge N,\;\|g_n\|_H\ge\varepsilon}}
\|u_{n+1}-u_n\|_H
\le
\frac{M_\delta}{\varepsilon}
\sum_{n=N}^{\infty}\alpha_n\|g_n\|_H^2
<\infty.
\]
Consequently, $\liminf_{\substack{n\to\infty\\n\in\mathcal I}}
\|g_n\|_H=0$. 
Choose $n_j\in\mathcal I$ with $n_j\uparrow\infty$
and $\|g_{n_j}\|_H\to0$. 
Since $\{E(u_{n_j})\}$ is bounded, the P.S. condition yields
a subsequence converging strongly in $H$ to some
$u_*'\in\mathcal M\cap\overline{\mathcal D}$.
By (i), $u_*'$ is a critical point of $E$. 
Moreover,
$0<\delta_3\le\|u_*'-u_*\|_H\le\delta_2<r_*$, 
%Since $u_*'\ne u_*$, 
this contradicts the choice of $r_*$.
Therefore $u_n\to u_*$ in $H$, completing the proof.
\end{proof}
\end{theorem}
\begin{remark}
Theorem~\ref{theorem:convergence} extends the global convergence analysis of~\cite[Theorem 4.3]{CLXY2025SISC} from the standard Nehari manifold to the generalized Nehari manifold $\mathcal{M}$. 
For simplicity, we state and prove the result only for the negative Riemannian gradient direction. 
Under corresponding assumptions on the search directions and the retraction, the arguments in~\cite{CLXY2025SISC} can be adapted to obtain analogous convergence results for gradient-related and strongly gradient-related directions on $\mathcal{M}$.
\end{remark}

\subsection{Local R-linear convergence rates}\label{subsec: linear convergence rate}

Following the global convergence analysis, we now study the local convergence rates of Algorithm~\ref{alg:1}. 
We establish local R-linear convergence rates for both the energy values and the iterates, addressing a question left open in NMOM~\cite{CLXY2025SISC}.
\begin{theorem}\label{theorem:convergence rate}
Under assumptions in Theorem~\ref{theorem:convergence}, let $\{u_n\}\subset \mathcal{M}$ be an infinite sequence generated by Algorithm~\ref{alg:1} using the generalized Nehari retraction~\eqref{Nehari retraction}, 
converging strongly in $H$ to $u_*$. %(By Theorem~\ref{theorem:convergence} (i), $u_*$ is a critical point of $E$). 
    % Let $g_u := \nabla_{\mathcal{M}}E(u) $.
If there exists a neighborhood $\mathcal{U}\subset H$ of $u_\ast$ and $\kappa_{\rm eb}>0$ such that
\begin{align}\label{eq:corecive}
    \|\nabla_{\mathcal{M}} E(u)\|_H^2
    \geq
    \kappa_{\rm eb}\bigl(E(u)-E(u_\ast)\bigr), \quad \forall\; u\in \mathcal{U}\cap\mathcal M,
\end{align}
then there exist constants $c_1,\;c_2>0$ and $q\in(0,1)$ such that for sufficiently large $n$, 
\begin{align}\label{eq:local rate result 1}
    |E(u_n)-E(u_\ast)|
    \leq
    c_1q^{n},
    \quad \|u_n - u_*\|_H \leq c_2 q^{n/2}. 
\end{align}

\end{theorem}

\begin{remark}
Condition \eqref{eq:corecive} can be viewed as a local {\em Polyak-{\L}ojasiewicz-type} gradient inequality for $E$ restricted to $\mathcal M$, formulated relative to $E(u_*)$. 
%which is a standard tool in non-convex optimization in $\mathbb{R}^n$ for linear convergence analysis.
\end{remark}
Before verifying Theorem~\ref{theorem:convergence rate}, we establish an eventual positive lower bound for the step sizes.  
\begin{lemma}\label{lem: alpha bound}
Under assumptions (A1)-(A3), let $\{u_n\}\subset \mathcal{M}$ be an infinite sequence generated by Algorithm~\ref{alg:1} using the generalized Nehari retraction~\eqref{Nehari retraction}, 
converging strongly in $H$ to $u_*$. 
Then there exists $\underline{\alpha}>0$ such that $\alpha_n\geq \underline{\alpha}$ for all sufficiently large $n$. 
\end{lemma}
\begin{proof}
%For all $u_n$, 
Set $\alpha_n': = {\alpha_n}/{\beta}>0$ and $\tilde{u}_n := \mathcal{R}_{u_n}(-\alpha_n' g_n)=\hat{m}(u_n-\alpha_n' g_n)$. 
If no backtracking occurs, then $\alpha_n = \alpha_n^0\geq \alpha_{\mathrm{min}}$. 
Otherwise, the preceding trial step $\alpha_n' = {\alpha_n}/{\beta}$ is rejected, so
\begin{align}\label{eq:alpha bound 1}
    E\left(\tilde{u}_n \right) - C_n >  -\alpha_n' \sigma \|g_n\|_H^2,\quad \sigma\in(0,1).
\end{align}
By Lemma~\ref{lem:seris convergence} and $\alpha_n \leq \alpha_{\max}$, we have $\lim_{n \to \infty} \alpha_n'\|g_n\|_H = 0$. 
By continuity of $\hat{m}$ and $\hat{m}(u_*)=u_*$, we obtain $\tilde{u}_n=\hat{m}(u_n-\alpha_n' g_n)\to \hat{m}(u_*)=u_*$. 
%It follows that $\tilde{u}_n$ also converges to $u_*$ as $n \to \infty$. 
Since $E\in C^2(H,\mathbb R)$, there exists $M_r>0$ such that
\begin{align}\label{eq:alpha bound 2}
E(\tilde{u}_n)-E(u_n)
\leq
\langle E'(u_n),\tilde{u}_n-u_n\rangle
+\frac{M_r}{2}\|\tilde{u}_n-u_n\|_H^2,\;\; 
\mbox{for\; sufficiently\;large}\; n. 
\end{align}
Recalling \eqref{eq:rho}, and using the constraint identities and $\langle E'(u_n), g_n\rangle=\|g_n\|_H^2$, we obtain  
\begin{align}\label{eq:alpha bound 3}
   \langle E'(u_n), \tilde{u}_n - u_n \rangle  
   % \langle E'(u_n), \rho_0(u_n - \alpha_n'g_n)(u_n - \alpha_n'g_n) + \sum_{j=1}^{k-1} \rho_j(u_n - \alpha_n'g_n)\phi_j \rangle 
   =   -\rho_0(u_n - \alpha_n'g_n) \alpha_n'\|g_n\|_H^2. 
\end{align}
Since $\rho_0$ is $C^1$, we have $\rho_0(u_n -\alpha_n'g_n) \to \rho_0(u_*) = 1$ as $n \to \infty$ and then $ \rho_0(u_n - \alpha_n'g_n) \geq \frac{1+\sigma}{2}$ holds 
for sufficiently large $n$ and $\sigma\in(0,1)$. 
Consequently, for sufficiently large $n$, 
\begin{align}\label{eq:alpha bound 4}
    \langle E'(u_n), \tilde{u}_n - u_n\rangle \leq -\frac{1+\sigma}{2} \alpha_n'\|g_n\|_H^2.
\end{align}
%holds for sufficiently large $n$.
Recall that $u_n \to u_*$ and $\alpha_n'g_n \to 0$ as $n \to \infty$. %Since the retraction is $C^1$ in $T \mathcal{M}$, there exists a constant $L>0$ s.t. for sufficiently large $n$, 
Since $\hat{m}$ is $C^1$ near $u_*$, it is locally Lipschitz there. 
Thus, for sufficiently large $n$, there exists $L>0$ s.t. , 
\begin{align}\label{eq:alpha bound 5}
    \|\tilde{u}_n -u_n\|_H = \| \mathcal{R}_{u_n}(-\alpha_n'g_n) - \mathcal{R}_{u_n}(0)\|_H =\| \hat{m}(u_n-\alpha_n'g_n) - \hat{m}(u_n)\|_H \leq L\alpha_n'\|g_n\|_H. 
\end{align}
Choose $K$ sufficiently large so that all the above estimates hold for $n\ge K$. Combining~\eqref{eq:alpha bound 2},~\eqref{eq:alpha bound 4} and~\eqref{eq:alpha bound 5} gives 
\begin{align}\label{eq:alpha bound 6}
    E(\tilde{u}_n) - E(u_n) \leq  -\frac{1+\sigma}{2}  \alpha_n'\|g_n\|_H^2 + \frac{M_r}{2}(L\alpha_n')^2\|g_n\|_H^2, \quad \forall\; n >K.
\end{align}
If the initial trial step is accepted, then $\alpha_n\ge\alpha_{\min}$. 
Otherwise, using the fact $E(u_n)\le C_n$ and combining ~\eqref{eq:alpha bound 1} and \eqref{eq:alpha bound 6} gives
\[ \alpha_n = \alpha_n' \beta > \frac{\beta(1 - \sigma)}{M_rL^2}.\] 
Taking $\underline{\alpha} = \min \{ \alpha_{\min}, {\beta(1-\sigma)}/({M_r L^2})\}$ completes the proof.  
\end{proof}

\begin{proof}[\textbf{Proof of Theorem~\ref{theorem:convergence rate}}]
By Lemma~\ref{lem:seris convergence} and the continuity of $E$, we have $C_n\downarrow E(u_*)$. 
In particular, $C_n-E(u_*)\ge0$ for every $n$. 
By convergence and Lemma~\ref{lem: alpha bound} choose $K$ sufficiently large that $u_n\in \mathcal U$ and $\alpha_n\ge\underline\alpha$ for all $n\ge K$. 
Then we have
\begin{align}\label{eq:alpha_bound 4}
    C_n - E(u_{n+1}) \geq \underline{\alpha}\sigma \|g_n\|_H^2, \quad \forall\; n \geq K.
\end{align}
We next establish a two-step contraction for $B_n:=C_n - E(u_*)$. 
The update formula \eqref{eq:comp_Ck} yields 
% , one has $Q_n  = 1+ \sum_{j=1}^n \varrho^j \leq \frac{1}{1-\varrho}$ and 
\begin{align}\label{eq:for R linear 1}
B_{n+1}%=C_{n+1} - E(u_*) 
= \frac{\varrho Q_{n} C_n + E(u_{n+1})}{Q_{n+1}} - E(u_*) = 
B_{n} %C_n - E(u_*) 
+ \frac{E(u_{n+1}) - E(u_*) - B_{n} %(C_n - E(u_*))
}{Q_{n+1}}.
\end{align}
Set $r:= {\underline{\alpha} \sigma\kappa_{eb}}/({ 1+ \underline{\alpha} \sigma\kappa_{eb}}) \in(0,1)$ and $\theta:= 1- r(1-\varrho)= 1- (1-\varrho){\underline{\alpha} \sigma\kappa_{eb}}/({ 1+ \underline{\alpha} \sigma\kappa_{eb}}) \in (0,1)$, $\sigma\in(0,1)$, $\varrho\in[0,1)$. 
We consider two cases.\\
\textbf{Case I:}  $E(u_{n+1}) - E(u_*) \leq (1-r)B_n%\left(C_n - E(u_*)\right)
$.  %It follows directly from ~\eqref{eq:C_k-non-increa} and ~\eqref{eq:for R linear 1} that 
Noticing $C_{n+2} \leq C_{n+1}$, $B_n\geq 0$, and $Q_{n+1}^{-1}\ge1-\varrho$ in ~\eqref{eq:C_k-non-increa}, \eqref{eq:for R linear 1} implies 
\begin{align}\label{eq:Case 1 result}
   B_{n+2}\leq B_{n+1}\leq \left(1- r(1-\varrho) \right) B_n = \theta B_n.
    %C_{n+1} - E(u_*) \leq \left(1- r(1-\varrho) \right) (C_n - E(u_*)) = \theta \left(C_n - E(u_*)\right)
\end{align}
\textbf{Case II:} $E(u_{n+1}) - E(u_*) > (1-r)B_n%\left(C_n - E(u_*)\right)
$. 
Combining ~\eqref{eq:corecive} and ~\eqref{eq:alpha_bound 4}, one has
\begin{align}\label{eq:for R linear 2}
    E(u_{n+1}) - E(u_*) \leq B_n %C_n - E(u_*) 
    - \sigma \underline{\alpha}\|g_n\|_H^2 \leq B_n %C_n - E(u_*) 
    - {\sigma \underline{\alpha}}{\kappa_{eb}}(E(u_n) - E(u_*)),\quad\forall\; n \geq K.
\end{align}
Substituting~\eqref{eq:for R linear 2} into~\eqref{eq:for R linear 1},  replacing $n$ by $n+1$, and using  Lemma~\ref{lem:seris convergence}  together with  $E(u_{n+1}) - E(u_*) > (1-r)B_n$, we obtain 
\begin{align} \label{eq:case 2 result}
B_{n+2} %C_{n+2} - E(u_*) 
&\leq B_{n+1} % C_{n+1} - E(u_*) 
- {\underline{\alpha} \sigma(1-\varrho)}{\kappa_{eb}  } (E(u_{n+1}) - E(u_*)) 
    % &\leq  \left(1-\frac{\underline{\alpha} \sigma(1-\varrho)}{\kappa_{eb} } (1-r)\right)(C_n - E(u_*)) \\ 
    \leq \theta B_{n},\quad\forall\; n \geq K. %(C_{n} - E(u_*)).
\end{align}
Combining \eqref{eq:Case 1 result} and \eqref{eq:case 2 result}, 
for every integer $m\geq 0$, since $\theta \in (0,1)$ and $C_{n+1} \leq C_{n}$, direct computations give 
\begin{align*}
B_{K+2m} \leq \theta^m B_K \leq (\sqrt{\theta}) ^{2m} \frac{B_K}{\sqrt{\theta}},\quad
B_{K+2m+1}  \leq \theta^m B_{K+1}   \leq  (\sqrt{\theta})^{2m+1} \frac{B_K}{\sqrt{\theta}},\quad m\geq 0.
%&C_{K+2m} - E(u_*) \leq \theta^m (C_K - E(u_*)) \leq (\sqrt{\theta}) ^{2m} \frac{C_K - E(u_*)}{\sqrt{\theta}},\\
%&C_{K+2m+1} - E(u_*) \leq \theta^m (C_{K+1} - E(u_*))  \leq  (\sqrt{\theta})^{2m+1} \frac{C_K - E(u_*)}{\sqrt{\theta}}.
\end{align*}
 Let $q = \sqrt{\theta} $ and $C = B_K/q^{K+1}
 %\frac{C_K - E(u_*)}{q^{K+1}}
 $, then we obtain 
 \begin{align}\label{eq:for R linear 3}
    0\leq B_n= C_n - E(u_*) \leq C q^{n}, \quad q\in (0,1), \quad \forall\; n\geq K.  
 \end{align}
Lemma~\ref{lem:seris convergence} states that $E(u_n) \leq C_n$, $Q_n \leq ({1-\varrho})^{-1}$. 
Together with~\eqref{eq:comp_Ck} and~\eqref{eq:for R linear 3}, we have 
 \begin{align}
     %|E(u_n) - E(u_*)| = |Q_n(C_n - E(u_*))- \varrho Q_{n-1} (C_{n-1} -E(u_*))| \leq \frac{C(1+{\varrho}/{q})}{1-\varrho}q^{n}, 
|E(u_n) - E(u_*)| = |Q_nB_n- \varrho Q_{n-1} B_{n-1}| \leq \frac{C(1+{\varrho}/{q})}{1-\varrho}q^{n},\quad \forall\; n\geq K+1.
 \end{align}
Taking $c_1 = {C(1+{\varrho}/{q})}/({1-\varrho})$ proves the first estimate in~\eqref{eq:local rate result 1}.
For the second estimate in~\eqref{eq:local rate result 1},  
combining~\eqref{eq:nonmonotone rule} and~\eqref{eq:comp_Ck} gives $C_{n+1} = C_{n} + ({E(u_{n+1}) - C_n})/{Q_{n+1}} \leq C_{n} - {\sigma \alpha_n\|g_n\|_H^2}/{Q_{n+1}}$. 
Then 
% In addition, in algorithm~\ref{alg:1}, $\alpha_{n} \leq \alpha_{\mathrm{max}}$.  
we have
\begin{align}\label{eq:for R linear 4}
    \alpha_{n} \|g_n\|_H^2 \leq \frac{Q_{n+1}}{\sigma}(C_n - C_{n+1}) \leq \frac{1}{\sigma(1 - \varrho)}B_n. %(C_n - E(u_*)). 
\end{align}
Using the local Lipschitz bound for $\hat{m}$ as in the proof of Lemma~\ref{lem: alpha bound}, there exists a constant $L>0$ such that for sufficiently large $n$, 
\[\|u_{n+1} - u_n\|_H = \|\hat{m}(u_n-\alpha_ng_n) - \hat{m}(u_n)\|_H \leq L \alpha_n \|g_n\|_H.\]
After increasing $K$ if necessary, the above estimate holds for all $n>K$. 
Combining this estimate with~\eqref{eq:for R linear 3} and \eqref{eq:for R linear 4} yields
\begin{align}\label{eq:for R linear 5}
\|u_{n+1} - u_n\|_H \leq L \alpha_n \|g_n\|_H  \leq L \sqrt{\alpha_{\mathrm{max}}{\alpha_n \|g_n\|_H^2}}\leq L \sqrt{\frac{\alpha_{\mathrm{max}}C}{\sigma(1-\varrho)}} {q}^{n/2}. %\quad \forall\; n\geq K.
\end{align}
%Note that the right-hand side is the $n$-th term of a convergent geometric sequence, hence  
Summing~\eqref{eq:for R linear 5} over the indices $j=n,n+1,\ldots$ and using $u_j\to u_*$ yield
\[\|u_n - u_*\|_H \leq  \sum_{j=n}^{\infty} \|u_{j+1} - u_j\|_H \leq L\sqrt{\frac{\alpha_{\mathrm{max}}C}{\sigma(1-\varrho)}} \sum_{j=n}^{\infty}{q}^{j/2} =  \frac{L}{1-\sqrt{q}}\sqrt{\frac{\alpha_{\mathrm{max}}C}{\sigma(1-\varrho)}}{q}^{n/2}. \]
Taking $c_2 = \frac{L}{1-\sqrt{q}}\sqrt{\frac{\alpha_{\mathrm{max}}C}{\sigma(1-\varrho)}}$ proves the second estimate in~\eqref{eq:local rate result 1}. 
\end{proof}

\section{Application to an indefinite semilinear elliptic problem}\label{sec:indefi_var_pro}
In this section, we apply the generalized Nehari manifold framework to the indefinite semilinear elliptic equation~\eqref{eq:perio_schro}, and verify the assumptions required for its variational formulation to provide the feasibility of Algorithm~\ref{alg:1} for seeking ground states. 

Let $H = H_0^1(\Omega)$ equipped with the inner product and induced norm
\[(u,v)_H = \int_{\Omega} \nabla u \cdot \nabla v\, d\mathbf{x}, \quad \|u\|_H^2 = \int_{\Omega} |\nabla u|^2 d \mathbf{x},\quad \forall\; u,\; v\in H. \]
Define a bilinear form
\[ B_{\lambda}(u,v) := \int_{\Omega} \left(\nabla u\cdot \nabla v - \lambda uv\right) d\mathbf{x}, \quad \forall u,v \in H. \]
The associated variational functional of \eqref{eq:perio_schro} given in \eqref{indefinite energy-sec1} can be written as
\begin{align}\label{indefinite energy}
  E(u) = \frac {1}{2}B_{\lambda}(u,u) - \frac{1}{p+1}\int_{\Omega} g|u|^{p+1}d\mathbf{x},\quad u\in H.
  \end{align}
Clearly, $E\in C^2(H,\mathbb R)$ and, for $u,v,w\in H$, 
\begin{align}
    \langle E'(u),v\rangle = B_{\lambda}(u,v) - \int_{\Omega} g|u|^{p-1}uv\,d\mathbf{x},\quad 
    \langle E''(u)w,v\rangle = B_{\lambda}(w,v) - p\int_{\Omega} g|u|^{p-1}wv\,d\mathbf{x}.
\end{align}
The critical points of $E$ are precisely the weak solutions of \eqref{eq:perio_schro}.  

Denote $0<\lambda_1\leq\lambda_2\leq\cdots$ as the Dirichlet eigenvalues of $-\Delta$, repeated according to multiplicity, and choose a corresponding  $L^2$-orthonormal (and thus $H$-orthogonal) eigenbasis $\{e_j\}$. Fix $\lambda\in[\lambda_{k-1}, \lambda_{k})$ in the semilinear Dirichlet problem~\eqref{eq:perio_schro} for some $k\geq 2$. Consider the $H$-orthogonal spectral decomposition $H = H^{+} \oplus H^0 \oplus H^{-}$, where $H^+$, $H^-$ and $H^0$ are the positive, negative and zero spectral subspaces of $-\Delta - \lambda I$, respectively. Precisely, $H^{+} = \overline{\text{span} \{e_k,e_{k+1},\cdots\}}$, $H^0=\ker(-\Delta - \lambda I)$. We set 
\[L:= H^- \oplus H^0 = \text{span}\{e_1,e_2,\cdots,e_{k-1}\}.\]
By \eqref{eq:generalized Nehari manifold}, the associated generalized Nehari manifold is given by 
\begin{align}\label{eq:N for indef}
 \mathcal{M} =  \left\{u\in H\backslash L:  B_{\lambda}(u,u) =\int_{\Omega} g|u|^{p+1}d\mathbf{x}, \, B_{\lambda}(u,e_i) =\int_{\Omega}g|u|^{p-1}ue_i\,d\mathbf{x}, \, 1\leq i \leq k-1 \right\}. 
\end{align}
The quadratic form is nonpositive on $L$. 
For $u\in L\setminus\{0\}$, $\langle E'(u),u\rangle= B_{\lambda}(u,u)-\int_\Omega g|u|^{p+1}\,d{\bf x}<0.$
Hence every nontrivial weak solution of~\eqref{eq:perio_schro} belongs to $\mathcal{M}$~\eqref{eq:N for indef}.

\begin{remark}
    When $\lambda < \lambda_1$,  the model problem \eqref{eq:perio_schro} is no longer indefinite.
    As established in~\cite{CLXY2025SISC}, the ground states in this case are 1-saddles and can be computed by NMOM.  Taking $L = \{0\}$,  the generalized Nehari manifold reduces to the classical Nehari manifold, and GNMOM recovers NMOM as a special case. Thus, the proposed framework also applies to the computation of ground states  in this special regime. 
\end{remark}
\subsection{Mathematical justification of basic assumptions}\label{subs:feasible 1}

In this subsection, we verify assumptions (A1)-(A3) and the P.S. condition on $\mathcal{M}$ introduced in Section~\ref{sec:gen_Ne_Man} for the functional $E$~\eqref{indefinite energy}  through several lemmas.  The proofs of these lemmas are given in   ~\ref{app:proof} for brevity. 

Following the work of Pankov in~\cite{pankov2005periodic}, we firstly introduce an equivalent norm  based on the spectral decomposition $H = H^+ \oplus H^0 \oplus H^-$.  For $u\in H$, write $u=u^++u^0+u^-$, where the components are the $H$-orthogonal projections onto $H^+$, $H^0$ and $H^-$, respectively. 
It follows that $\|u\|_H^2 = \|u^+\|_H^2 +\|u^-\|_H^2 +\|u^0\|_H^2$.  Define 
\[\|u\|_P^2 = B_{\lambda}(u^+,u^+)- B_{\lambda}(u^-,u^- )+ \|u^0\|_H^2, \quad \forall\; u\in H. \]
Clearly $\|\cdot\|_P$ is a norm in $H$.  The following lemma establishes the equivalence of $\|\cdot\|_P$ and $\|\cdot\|_H$, which is important in the subsequent analysis.  

\begin{lemma}\label{lem:equiv}
There exist constants $0<c_1\leq c_2$ such that 
\[c_1\|u\|_H \leq \|u\|_P \leq  c_2\|u\|_H, \quad \forall\; u\in H. \]
\end{lemma}
We verify (A1) by proving that each fiber admits a unique critical point, that is $\hat{m}(w)$ of $E$ on $[L,w]$ for every $w\in H\backslash L$ in the following lemma. 
\begin{lemma}\label{lem:unique global maximum}
For the functional $E$ defined in \eqref{indefinite energy}, the following statements hold. 
\begin{itemize}
\item[(i)] For each $w \in H \backslash L$, the restriction of $E$ to $[L,w]$ has a critical point $\hat{m}(w)\in \mathcal{M}$. 
\item[(ii)] For $u\in\mathcal{M}$, $E(u+z)< E(u)$, whenever $u+ z\in [L,u]$, $z\not \equiv0$. 
\end{itemize}
Consequently, $\hat{m}(w)$ is the unique critical point and the unique global maximizer of $E$ to $[L,w]$.
\end{lemma}

%We next verify (A2). 
The following lemma verifies (A2) that $E''(u)$ is negative definite on $\mathbb{R}u \oplus L$ for all $u\in \mathcal{M}$. 
\begin{lemma}\label{lem:E_neg_def}
   	For every $ u \in \mathcal{M}$,
   	\begin{align}
   	\langle E''(u)v,v\rangle < 0, \quad\forall\; 0\not \equiv v = tu+\phi\in \mathbb{R}u\oplus L.
   	\end{align} 
\end{lemma}

Finally, the following lemma verifies (A3). 

 \begin{lemma}\label{lem:proof of A3}
There exists a constant $\delta>0$ such that 
%$E(u)\geq \delta$ for all $u\in \mathcal{M}$. 
%Furthermore, $\|u^+\|_H \geq \delta$ and $\int_{\Omega} g|u|^{p+1} d\mathbf{x} \geq \delta$ for all $u\in \mathcal{M}$.
\[E(u)\geq \delta,\quad
\|u^+\|_H \geq \delta,\quad 
\int_{\Omega} g|u|^{p+1} d\mathbf{x} \geq \delta,\quad \forall\; u\in \mathcal{M}.\]
 \end{lemma}

We next establish the boundedness  of the energy sublevel sets on $\mathcal M$~\eqref{eq:N for indef},  
and verify the P.S. condition in the nonresonant case, namely, when $H^0=\{0\}$.

\begin{lemma}\label{lem:u is bound}
For every $C>0$, the sublevel set 
$\mathcal{E}_{C}: = \{u\in \mathcal{M}:E(u) \leq C\}$ 
is bounded in $H$. 
\end{lemma}
\begin{lemma}\label{lem:PS condition}
% If $H^{0} = \{0\}$, then $E|_{\mathcal M}$ satisfies P.S. condition.
If $H^{0} = \{0\}$, then $E$ satisfies P.S. condition on $\mathcal{M}$.
\end{lemma}

In conclusion, assumptions (A1)-(A3) are satisfied by taking $L = H^- \oplus H^{0}$. This ensures that $\mathcal{M}$ is indeed a $C^1$ submanifold of $H$ and establishes the local minimization characterization of the $k$-saddle for the indefinite elliptic problem~\eqref{eq:perio_schro}. In particular, when $H^0 = \{0\}$, the P.S. condition on $\mathcal{M}$ is verified,  ensuring the existence of the global minimum of $E$ on $\mathcal{M}$, which is the  ground state. These establish the mathematical justifications for implementing Algorithm~\ref{alg:1} to compute  the ground states by solving  $\min_{ u\in \mathcal{M}} E(u)$. 
% Therefore,  Algorithm~\ref{alg:1} is applicable to compute the ground states by solving  $\min_{ u\in \mathcal{M}} E(u)$. 

\subsection{Implementation details}\label{subsec:impletation}
Based on the theoretical results in Subsection~\ref{subs:feasible 1}, we present the implementation details  of Algorithm~\ref{alg:1} in computing the ground states  for~\eqref{eq:perio_schro}. Here, 
\[ L = \text{span} \{e_1,\cdots,e_{k-1}\}, \quad \text{for} \quad \lambda_{k-1} \leq \lambda <\lambda_k. \]
Beyond the ground state,  we can compute different $k$-saddles by adjusting  $L$; see Subsection~\ref{subsec:multiple}. 
For $u\in\mathcal M$, the tangent space is given by
\begin{align}\label{eq:tan_spa_indef}
T_u\mathcal M\!=\!
\left\{
\xi\in H: 2B_{\lambda}(u,\xi) =(p+1)\int_{\Omega}g|u|^{p-1}u\xi d\mathbf{x},\, B_{\lambda}(e_j,\xi) =p\int_{\Omega}g|u|^{p-1}e_j\xi d\mathbf{x},\, 1\leq j\leq k-1\right\}\!.\!
  \end{align}

{\bf Riemannian gradient.} 
At each iterate $u_n\in\mathcal M$, we first compute the $H$-gradients
of $E$ and $G_j$ by solving $k+1$ Poisson problems.
Specifically, we find $\varphi,\psi_0,\ldots,\psi_{k-1}\in H$
such that, for all $v\in H$,
\begin{align}
\int_\Omega\nabla\varphi\cdot\nabla v\,d\mathbf x
&=
\int_\Omega
\left(
\nabla u_n\cdot\nabla v-\lambda u_nv
-g|u_n|^{p-1}u_nv
\right)\,d\mathbf x,
\label{eq:poisson for nablaE}\\
\int_\Omega\nabla\psi_0\cdot\nabla v\,d\mathbf x
&=
\int_\Omega
\left[
2(\nabla u_n\cdot\nabla v-\lambda u_nv)
-(p+1)g|u_n|^{p-1}u_nv
\right]\,d\mathbf x,
\label{eq:poisson for nablaG_0}\\
\int_\Omega\nabla\psi_j\cdot\nabla v\,d\mathbf x
&=
\int_\Omega
\left(
\nabla e_j\cdot\nabla v-\lambda e_jv
-pg|u_n|^{p-1}e_jv
\right)\,d\mathbf x,
\quad j=1,\ldots,k-1.
\label{eq:poisson for nablaG_j}
\end{align}
% {\color{red}Similar as the Poisson problem~\eqref{eq:initial guess}, the gradient problems~\eqref{eq:poisson for nablaE}-
% \eqref{eq:poisson for nablaG_j} are also solved by the finite element method.} 
These solutions satisfy
$\varphi=\nabla E(u_n)$ and
$\psi_j=\nabla G_j(u_n)$ for $j=0,\ldots,k-1$.
The Riemannian gradient is then obtained by the orthogonal projection
\(
\nabla_{\mathcal M}E(u_n)=P_{u_n}(\nabla E(u_n)),
\) 
where $P_{u_n}$ is defined in
\eqref{eq:traditional projection}.

\vspace{1ex}
{\bf Generalized Nehari retraction.} 
For $v_n=u_n+\alpha_n\eta_n\notin L$, where
$\eta_n\in T_{u_n}\mathcal M$, the generalized Nehari retraction
\[
\mathcal R_{u_n}(\alpha_n\eta_n)
=\hat m(v_n)
=\rho_0(v_n)v_n+\sum_{j=1}^{k-1}\rho_j(v_n)e_j,
\] 
is obtained by obtaining  the unique solution $w = \hat{m}(v_n) \in [L,v_n] $  of the following nonlinear system 
\begin{align}\label{eq:nonlinear algbraic1}
\int_\Omega
\left(
\nabla w\cdot\nabla v_n
-\lambda wv_n-g|w|^{p-1}wv_n
\right)\,d\mathbf x &=0,\\ \label{eq:nonlinear algbraic2}
\int_\Omega
\left(
\nabla w\cdot\nabla e_j
-\lambda we_j-g|w|^{p-1}we_j
\right)\,d\mathbf x &=0,
\quad j=1,\ldots,k-1, 
\end{align}
which is essentially a $k \times k$ nonlinear algebraic system for $\boldsymbol{\rho}(v_n) \in \mathbb{R}^+ \times \mathbb{R}^{k-1}$. 
Alternatively, a  more stable numerical strategy    is  to find  the  unique maximizer
\[
\boldsymbol\rho(v_n)
=
\operatorname*{arg\,max}_{
(t_0,\cdots,t_{k-1})\in\mathbb{R}^+\times\mathbb R^{k-1}}
E\biggl( t_0v_n+\sum_{j=1}^{k-1}t_je_j\biggr).
\]

\section{Numerical results}\label{sec:numerical result}
In this section, we assess the numerical performance of Algorithm~\ref{alg:1}. 
We first examine its local convergence in computing ground states of the indefinite semilinear elliptic problem~\eqref{eq:perio_schro}. 
Then we investigate the properties of the computed ground states. 
Finally, we extend the algorithm to compute multiple solutions of~\eqref{eq:perio_schro}.

Unless otherwise specified, the parameters of
Algorithm~\ref{alg:1} are $\sigma =10^{-3}$, $\beta = 0.25$, $\varrho = 0.85$, $\alpha_{\min} = 0.001$, $\alpha_{\max} = 10$ and $\varepsilon_{\mathrm{tol}} = 10^{-6}$. 
The initial trial step size is chosen as
\begin{equation}\label{eq:BB}
\alpha_n^0=
\begin{cases}
\alpha_n^{\mathrm{BB}},
& n\ge1,\ \alpha_n^{\mathrm{BB}}\ \text{is well defined and }
  \alpha_n^{\mathrm{BB}}\in[\alpha_{\min},\alpha_{\max}],\\
\tau_0,
& \text{otherwise},
\end{cases}
\end{equation}
where $\tau_0\in[\alpha_{\min},\alpha_{\max}]$ is a prescribed constant and $\alpha_n^{\mathrm{BB}}$ is the Barzilai-Borwein-type step size~\cite{2017AdaptiveBB,Liu2023nonmonotone,CLXY2025SISC}:
\[
\alpha_n^{\mathrm{BB}}
=
\begin{cases}
\displaystyle
\frac{\|s_{n-1}\|_H^2}
{|(s_{n-1},y_{n-1})_H|},
& n\ \text{even},\\[2ex]
\displaystyle
\frac{|(s_{n-1},y_{n-1})_H|}
{\|y_{n-1}\|_H^2},
& n\ \text{odd}, 
\end{cases}
\]
with $
s_{n-1}:=u_n-u_{n-1}$ and $
y_{n-1}:=
\nabla_{\mathcal M}E(u_n)-\nabla_{\mathcal M}E(u_{n-1})$. 
 The initial iterate is chosen as $u_0=\hat m(v_0)$, where 
$v_0 \in H\setminus L$ solves
\begin{equation}\label{eq:initial guess}
\begin{cases}
-\Delta v_0(x,y)=c(x,y), & (x,y)\in\Omega,\\
v_0(x,y)=0, & (x,y)\in\partial\Omega. 
\end{cases}
\end{equation}
In computing the ground states, we choose 
\begin{align}\label{eq:c_xy}
c(x,y)=
\begin{cases}
1, & |(x,y)-(x_c,y_c)|\le r,\\
0, & \text{otherwise}, 
\end{cases}
\end{align}  where $(x_c,y_c)\in\Omega$ %= (-1,1)^2$
and $r>0$ are prescribed parameters. 
To break spatial symmetries, the discrete source values are multiplied
by independent random factors uniformly distributed on $(0,1)$.
Unless otherwise specified, we use
$(x_c,y_c)=(0.75,0.5)$ and $r=0.1$.  

  The Poisson problems in computing the Riemannian gradient~\eqref{eq:poisson for nablaE}-\eqref{eq:poisson for nablaG_j} and initial guess~\eqref{eq:initial guess} are solved by the finite element method.
For $\Omega=(-1,1)^2$, we use a uniform $400\times400$ mesh of rectangular elements.   The nonlinear algebraic system~\eqref{eq:nonlinear algbraic1}-\eqref{eq:nonlinear algbraic2} defining the  retraction is solved using a combination of Newton's method and
MATLAB's \texttt{fminunc} solver. 
The result obtained in the
preceding retraction solve is used as the initial iterate for the next
solve. If the trial step size falls below $10^{-4}$ during backtracking, the nonlinear algebraic system is solved  with the initial guess reset to 
$(1,0,\ldots,0)^\top$.

\subsection{Performance test} %Performance test}
To illustrate the local convergence of Algorithm~\ref{alg:1} when computing a ground state of problem~\eqref{eq:perio_schro}, we monitor the energy difference $E(u_n)-E(u_\ast)$ and the iterate error $\|u_n-u_\ast\|_H$. 
Here, $u_\ast$ denotes the final iterate of the corresponding run and serves as a reference approximation. 
We compare two initial trial step strategies: a fixed initial trial step size $\alpha_n^0=5$ and the safeguarded BB-type rule~\eqref{eq:BB} with $\tau_0=5$.

\begin{figure}[!htb]
    \centering
    \subfloat{\includegraphics[width=0.35\textwidth]{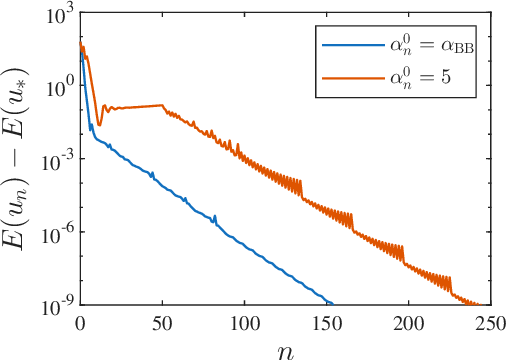}}\quad
    \subfloat{\includegraphics[width=0.35\textwidth]{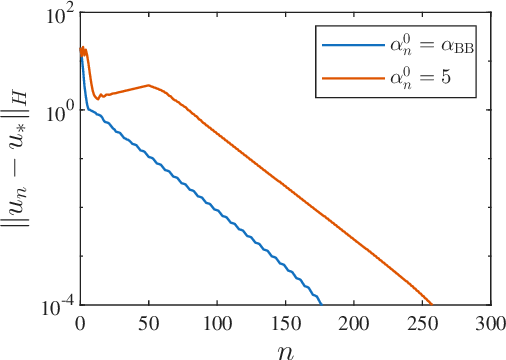}} 
    \caption{Convergence behavior of energy difference $E(u_n) - E(u_*)$ (left) and iterate errors $\|u_n - u_*\|_H$ (right) versus the iteration number, comparing the fixed initial trial step size $\alpha_n^0=5$ with the safeguarded BB rule~\eqref{eq:BB}, using $\tau_0=5$. 
    Here $u_{*}$ is the final iterate of the corresponding run.}
    \label{fig:convergence rate}
\end{figure}

Figure~\ref{fig:convergence rate} presents the results for $\Omega = (-1,1)^2$, $\lambda = 12$, $g(\mathbf{x}) = |\mathbf{x}|^6$ and 
$p=3$.
The energy difference $E(u_n)-E(u_\ast)$ exhibits small oscillations, which are compatible with the nonmonotone line search. 
In the local regime, both the energy difference and the iterate error display approximately linear downward trends on the semilogarithmic plots, which indicates a geometric rate. 
These observations are consistent with the local R-linear convergence established in Theorem~\ref{theorem:convergence rate}. 
Moreover, the BB strategy reaches comparable energy and iterate error levels in fewer iterations than the constant initial trial step strategy in this test.

 \subsection{ Ground-state structure and parameter dependence }

In this subsection, we apply Algorithm~\ref{alg:1} to investigate the structure and parameter dependence of numerical ground-state candidates for problem~\eqref{eq:perio_schro} on $\Omega=(-1,1)^2$, with $p=3$
and $g(\mathbf x)=|\mathbf x|^l$. 
The experiments examine sensitivity
to initialization, agreement with the predicted Morse index, and
changes in energy and symmetry as $\lambda$ and $l$ vary. 
Recall that 
\[
L=H^-\oplus H^0
=\operatorname{span}\{e_1,\ldots,e_{k-1}\},
\qquad \lambda_{k-1}\le\lambda<\lambda_k.
\]
For $\lambda=9,16,22,28$, they lie in different spectral gaps of the
Dirichlet Laplacian, 
\[9\in (\lambda_1,\lambda_2),\quad 16\in (\lambda_3,\lambda_4),\quad 22\in (\lambda_4,\lambda_5),\quad
28\in (\lambda_6,\lambda_7),\]
with $\lambda_1={\pi^2}/2$, $\lambda_2=\lambda_3={5\pi^2}/{4}$, $\lambda_4=2{\pi^2}$, $\lambda_5=\lambda_6={5\pi^2}/{2}$ and $\lambda_7={13\pi^2}/4$. 

\begin{figure}[!t]
    \centering
    \subfloat[$(x_c,y_c) \!=\! (0,0.5), r \!=\! 0.1$]{\includegraphics[width = 0.26\linewidth]{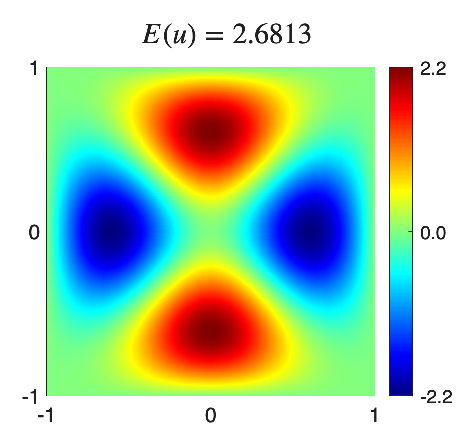}} \quad  
    \subfloat[$(x_c,y_c) \!=\! (0.75,0), r \!=\! 0.1$] {\includegraphics[width = 0.26\linewidth]{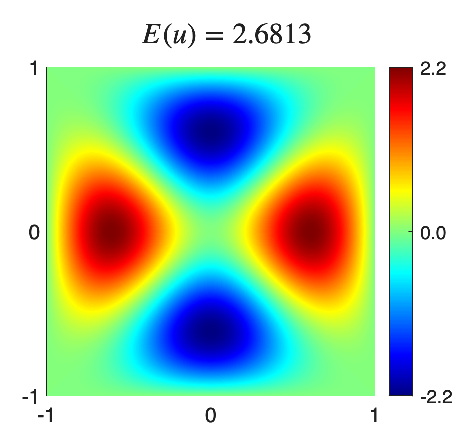}}  \quad 
    \subfloat[$(x_c,y_c) \!=\! (0.75,0.5), r \!=\! 0.1$]{\includegraphics[width = 0.26\linewidth]{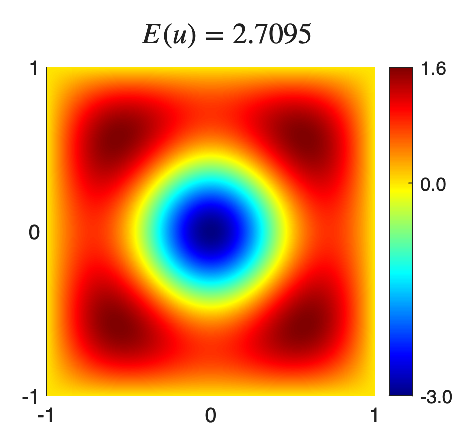}} 
    \caption{Computed solutions of~\eqref{eq:perio_schro} with $p=3$, $g(\mathbf x)=|\mathbf x|^l$, $l=0$, and different initial settings $(x_c,y_c)$ in~\eqref{eq:initial guess}. }
    \label{fig:initial_test}
\end{figure}

\begin{figure}
     \centering
     \includegraphics[width=0.95\linewidth]{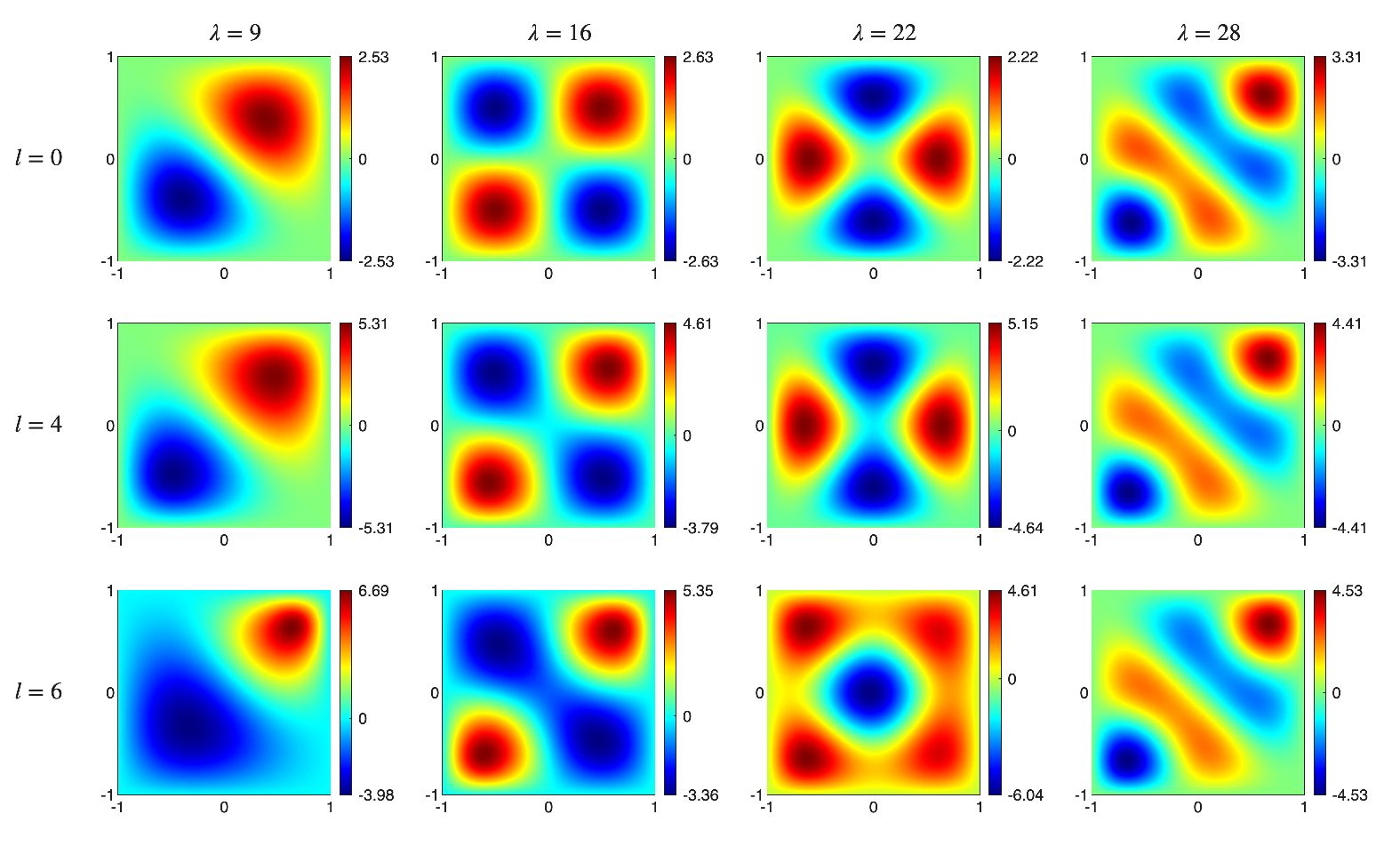}
     \caption{Ground-state candidates of \eqref{eq:perio_schro} with $p=3$ and $g(\mathbf x)=|\mathbf x|^l$ as $\lambda$ and $l$ vary.}
     \label{fig:ground_u}
 \end{figure}

\textbf{Sensitivity to initialization.} 
We first set $l=0$. 
For $\lambda = 22$, different initial guesses lead
to solutions with different energies and spatial profiles, see Figure~\ref{fig:initial_test}. 
We select the lowest-energy solution
among those obtained as a numerical ground-state candidate $u_g$. 
For $\lambda=9,16,28$, we test the same initial settings as for
$\lambda=22$. 
For each value of $\lambda$, the resulting energies
agree to four decimal places. 
Representative candidates, together with
the selected candidate $u_g$ for $\lambda=22$, are shown in the first row of
Figure~\ref{fig:ground_u}. 

\begin{figure}[!t]
   	\centering
   	\includegraphics[width=0.40\textwidth]{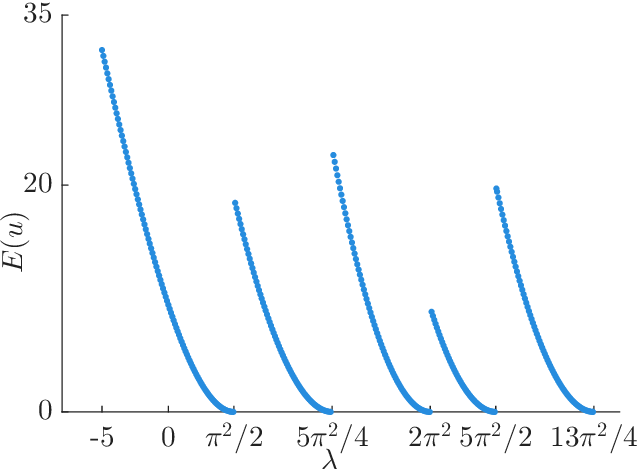}
   	\caption{Energy of the computed  ground state w.r.t. the coefficient $\lambda$ when $p=3$, $g(\mathbf x)=|\mathbf x|^l$ and $l=0$.}
   	\label{fig.relation of E and lambda}
   \end{figure}

 \textbf{Morse index and spectral dependence.} 
We compute the Morse index by counting the negative eigenvalues of the
finite-element Hessian, including multiplicities.
For $\lambda=9,16,22,28$, the computed $\operatorname{MI}=2,4,5,7$,
respectively, in agreement with the prediction $\operatorname{MI}=%1+\dim L=
k$ in Theorem~\ref{thm:variational-characterization};
see Table~\ref{tab:MI}. 
Figure~\ref{fig.relation of E and lambda} shows the dependence of the computed candidate energy on $\lambda$ for $l=0$. 
The sampled curve suggests jump-like changes near eigenvalues of the Dirichlet Laplacian.

 {\bf Effect of the nonlinear weight.} 
The remaining rows of Figure~\ref{fig:ground_u} illustrate the effect of increasing $l$. 
For $\lambda = 9$, the approximate antisymmetry about $y = -x$ observed at $l = 0,4$ is lost at $l = 6$. 
For $\lambda=16$, the approximate antisymmetry about $x=0$ at $l=0$ is no longer present at $l=4,6$. 
For $\lambda=22$, the alternating four-lobe pattern at $l=0,4$ is replaced at $l=6$ by a central negative trough surrounded by four positive peaks. 
These observations provide numerical evidence of
symmetry breaking among the computed candidates as $l$ increases, qualitatively similar to the behavior reported for ground states of
the H\'enon equation, corresponding to $\lambda=0$, in~\cite{CLXY2025SISC}.


\begin{table}[!t]
\centering
\setlength{\tabcolsep}{4pt}
\caption{Computed Morse index of numerical ground-state
candidates $u_g$ for~\eqref{eq:perio_schro} with $p=3$, $g(\mathbf x)=|\mathbf x|^l$, $l=0$. 
Here,  $\operatorname{MI}(u_g)$ is the number of negative eigenvalues of
the discrete Hessian $E''(u_g)$, counted with multiplicity (marked with underlines). 
}
\label{tab:MI}
\begin{tabular}{clcl}
\hline
$\lambda$ & $E(u_g)$ 
%& $\operatorname{MI}(u_g)$
& $\operatorname{MI}(u_g)$
& Negative eigenvalues of $E''(u_g)$ \\
\hline
$9$& $ 4.0067$ %& $2$
&$2$& $-10.9363, -7.1012$ \\
$16$& $ 6.0779$ %&$4$
& $4$& $-16.9604, -12.0589, \underline{-12.0589}, -7.7374$ \\
$22$& $ 2.6813 $ %&$5$
& $5$& $-21.2063, -14.6663, \underline{-14.6663}, -5.4828, -4.5592$ \\
$28$& $6.1823 $ %&$7$
& $7$& $\begin{gathered}-28.4018, -24.0371, -20.1868, -17.8964,
-9.0986, -8.1194, -7.8769
\end{gathered}$ \\
\hline
\end{tabular}
\end{table}
  
\subsection{Extension to  multiple solutions via subspace selection }\label{subsec:multiple}
 
In this subsection, we apply Algorithm~\ref{alg:1} to compute multiple solutions of problem~\eqref{eq:perio_schro} on $\Omega = (-1,1)^2$, with $p=3$, $l=0$ and $\lambda\in\{10,18\}$. 
Szulkin and Weth~\cite{SZULKIN2009} established the existence of infinitely many pairs of nontrivial solutions for this problem. 
Their multiplicity results leave  the Morse index of the solutions unspecified. 
To seek different multiple solutions, we enlarge $L$ by including previously computed solutions. 
Assumptions (A1)-(A3) remain unverified for the enlarged subspaces, so the natural constraint property has not yet  been established for these choices of $L$. 
We therefore treat these computations as an empirical extension of GNMOM and use the full $H$-gradient norm as the stopping criterion, 
\[
\|\nabla E(u_n)\|_H\leq 10^{-6}.
\]
We employ the same numerical procedures for computing the Riemannian gradient and the retraction as those used in the ground-state computations, with the eigenfunctions $e_j$ replaced by the basis functions of the current subspace $L$.

\begin{figure}[!t]
    \centering
    \begin{minipage}[l]{0.1\linewidth}
        \raggedleft
        {\scriptsize  $\lambda=10$}
    \end{minipage} 
     \hspace{-30pt}
    \begin{minipage}[c]{0.89\linewidth}
        \centering
        \subfloat[$u_1$]{\includegraphics[width=0.24\linewidth]{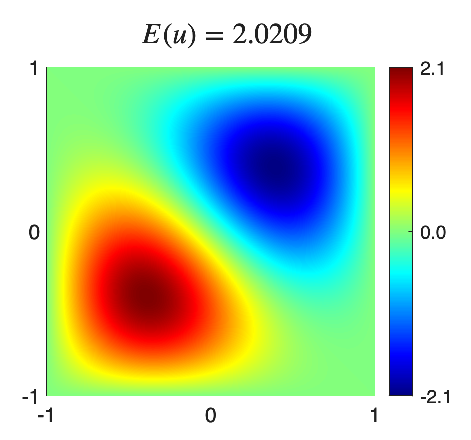}} \quad \quad  %
        \subfloat[$u_2$]{%
            \includegraphics[width=0.24\linewidth]{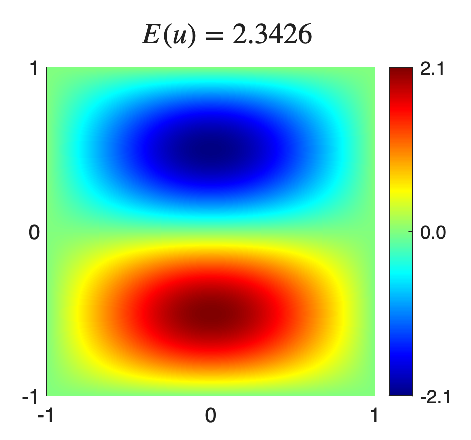}} \quad \quad  %
        \subfloat[$u_3$]{%
            \includegraphics[width=0.24\linewidth]{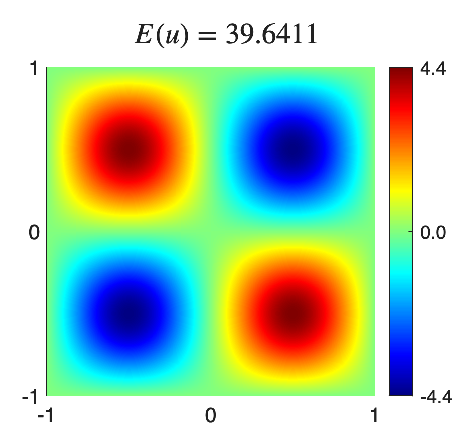}}%
    \end{minipage} \\
    \vspace{-8pt}
        \begin{minipage}[c]{0.1\linewidth}
        \raggedleft
        {\scriptsize $\lambda=18$}
    \end{minipage}
     \hspace{-30pt}
    \begin{minipage}[c]{0.89\linewidth}
        \centering
        \subfloat[$u_1$]{%
            \includegraphics[width=0.24\linewidth]{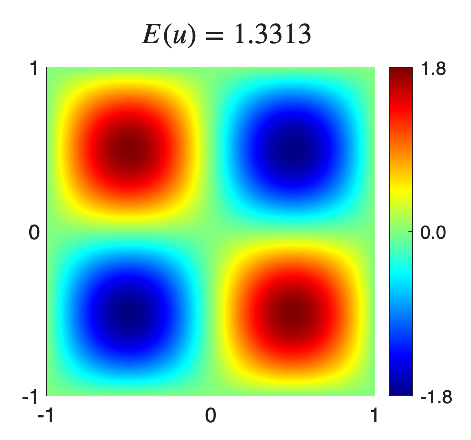}} \quad \quad  % 
        \subfloat[$u_2$]{%
        \includegraphics[width=0.24\linewidth]{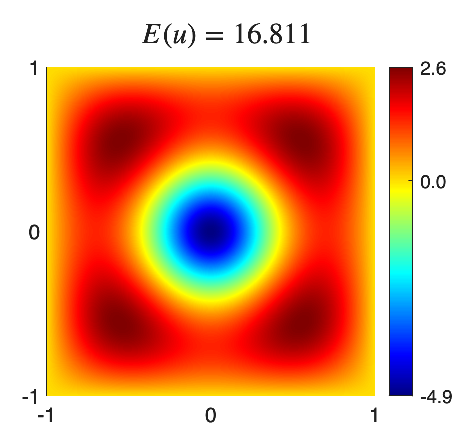}} \quad \quad  %
        \subfloat[$u_3$]{%
        \includegraphics[width=0.24\linewidth]{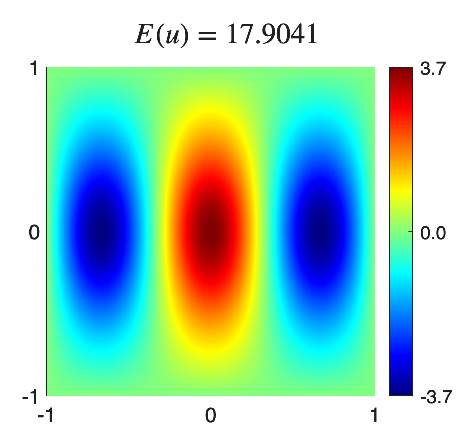}}%
    \end{minipage}
    \caption{Profiles of computed multiple solutions to~\eqref{eq:perio_schro} on $\Omega = (-1,1)^2$, with $p = 3$, $l=0$ and $\lambda\in\{10,18\}$. 
    The corresponding subspaces and initial settings are in Table~\ref{tab:indef_multi_sol}.}
    \label{fig-p-3_l-0_lambda-10-18_highMI}
\end{figure}

Table~\ref{tab:indef_multi_sol} lists the initial settings and subspaces $L$, and Figure~\ref{fig-p-3_l-0_lambda-10-18_highMI} shows the resulting solution profiles.  
For the initial ground-state searches, we used $L = \mathrm{span} \{e_1\}$ at $\lambda = 10$, where $\lambda_1< \lambda = 10 < \lambda_2$, and $L = \mathrm{span}\{e_1,e_2,e_3\}$ at $\lambda = 18$, where $\lambda_3< \lambda = 18 < \lambda_4$. 

The corresponding computed Morse index were $2$ and $4$, respectively. 
For each additional solution obtained with an enlarged subspace in the reported computations, the computed Morse index equaled $\dim L+1$, where $L$ is the subspace used to compute that solution.

\begin{table}[!t]
    \centering
   \caption{Subspaces $L$ and initial settings $c(x,y)$ in ~\eqref{eq:initial guess} to compute multiple solutions for~\eqref{eq:perio_schro} when $\Omega = (-1,1)^2, p = 3, l=0$, with profiles shown in Figure~\ref{fig-p-3_l-0_lambda-10-18_highMI}. 
   $\mathrm{MI}(u)$ is the number of negative eigenvalues of the discrete Hessian $E''(u)$, counted with multiplicity.  }
    \label{tab:indef_multi_sol}
    \begin{tabular}{clllcl}
        \hline
       $\lambda$ & $u$ & $L$ & $c(x,y)$ & $\mathrm{MI}(u)$ & Profiles \\
        \hline
       \multirow{3}{*}{$\lambda = 10$} & $u_1$
        & $\operatorname{span}\{e_1\}$ & $e^{2x^2+y^2}(1-x^2)(1-y^2)$
        & $2$ & Figure~\ref{fig-p-3_l-0_lambda-10-18_highMI}(a)  \\
        
        & $u_2$
        & $\operatorname{span}\{e_1,u_1\}$ & $e^{x^2+2y^2}(1-x^2)(1-y^2)$
        & $3$  & Figure~\ref{fig-p-3_l-0_lambda-10-18_highMI}(b)\\
        & $u_3$
        & $\operatorname{span}\{e_1,u_1,u_2\}$ & $e^{x^2+y^2}(1-x^2)(1-y^2)$
        & $4$ & Figure~\ref{fig-p-3_l-0_lambda-10-18_highMI}(c)\\ \cline{2-6}
        \multirow{3}{*}{$\lambda = 18$} & $u_1$
        & $\operatorname{span}\{e_1,e_2,e_3\}$ & $e^{2x^2+y^2}(1-x^2)(1-y^2)$
        & $4$ & Figure~\ref{fig-p-3_l-0_lambda-10-18_highMI}(d) \\
        & $u_2$
        & $\operatorname{span}\{e_1,e_2,e_3,u_1\}$ & $e^{2x^2+y^2}(1-x^2)(1-y^2)$ 
        & $5$ & Figure~\ref{fig-p-3_l-0_lambda-10-18_highMI}(e) \\
        & $u_3$
        & $\operatorname{span}\{e_1,e_2,e_3,u_1,u_2\}$ & $e^{2x^2+y^2}(1-x^2)(1-y^2)$
        & $6$ & Figure~\ref{fig-p-3_l-0_lambda-10-18_highMI}(f) \\ \hline
    \end{tabular}

\end{table}

\section{Conclusion}\label{sec:conclusion}
In this paper, based on the generalized Nehari set $\mathcal{M}$, we develop a generalized Nehari manifold optimization method (GNMOM) for computing $k$-saddles of nonlinear functionals on Hilbert spaces. 
Under suitable assumptions, we characterize nondegenerate $k$-saddles as local minimizers on a generalized Nehari manifold, which extends the  Nehari manifold optimization framework from Morse index one to Morse index $k$.
By using this characterization, we propose a nonmonotone Riemannian steepest-descent algorithm, specifying retractions, tangential descent directions and step-size rules. 
Specifically, we establish both global convergence and local R-linear convergence of the proposed algorithm under the stated assumptions. 
The local analysis also applies to NMOM as the $k=1$ special case, supplementing its existing global convergence theory with a local convergence-rate guarantee. 
Numerical experiments on semilinear elliptic equations with indefinite variational structure support the convergence analysis and demonstrate the computation of ground-state candidates with the predicted Morse index. 
% GNMOM can be viewed as a generalization of the Nehari manifold optimization method for computing \(1\)-saddles. 
However, the additional constraints in GNMOM introduce further computational costs: evaluating the Riemannian gradient requires resolving $k$ normal components, while computing the retraction involves solving a coupled system of $k$ nonlinear algebraic equations. 
These requirements motivate future work on algorithms with faster local convergence and more efficient projection and retraction procedures. 
Another direction is to extend the framework to saddle point problems subject to constraints arising from physical models, such as mass or normalization constraints.

\

\hspace{-1.6em}\textbf{Acknowledgements} \;  {The work of Z.~Chen and Z.~Xie was supported by the NSFC grant 12171148 and the Major Program of Xiangjiang Laboratory, China (No.~22XJ01013). The work of W.~Liu was supported by NSFC grant 12571448 and the Innovation Research Foundation of NUDT (No.~202402-YJRC-XX-002). The work of W.~Yi was supported by the NSFC grant 12471374, Hunan Provincial Natural Science Foundation (No.~2025JJ40001).} 
% Part of this work was done when W.~Yi was visiting Department of Mathematics, National University of Singapore under the support of the China Scholarship Council.}
\bibliographystyle{abbrv}
\bibliography{ref}

\normalsize

\appendix
\section{Proofs}\label{app:proof}
\begin{proof}[\bf Proof of Lemma~\ref{lem:equiv}]
For $u^+=\sum_{j=k}^\infty a_je_j\in H^+$, $\|u^+\|_H^2=\sum_{j=k}^\infty\lambda_j|a_j|^2$ and $B_{\lambda}(u^+,u^+)=\sum_{j=k}^\infty(\lambda_j-\lambda)|a_j|^2$. 
Setting $c_+=\sqrt{1- {\lambda}/{\lambda_{k}}}\in(0,1)$, 
one has 
\begin{align}\label{eq:lem P-norm 1}  
c_+^2\|u^+\|_H^2 \leq B_{\lambda}(u^+,u^+) \leq \|u^+\|_H^2.
\end{align}
If $H^-=\{0\}$, then $\|u\|_P^2=B_{\lambda}(u^+,u^+)+\|u^0\|_H^2$, and the assertion is straightforward:
%Taking $0<c_1=c_+<c_2=1$, we have 
\begin{align*}
   c_+^2\|u\|_H^2\leq c_+^2\|u^+\|_H^2 + \|u^0\|_H^2 \leq \|u\|_P^2 \leq \|u^+\|_H^2 + \|u^0\|_H^2= \|u\|_H^2. 
\end{align*}
Otherwise, if $H^-\neq\{0\}$, writing $u^-=\sum_{\lambda_j<\lambda}b_je_j\in H^-$, there holds $\|u^-\|_H^2=\sum_{\lambda_j<\lambda}\lambda_j|b_j|^2$, $B_{\lambda}(u^{-},u^{-})=\sum_{\lambda_j<\lambda}(\lambda_j-\lambda)|b_j|^2$, and % 
%$\lambda_{1}  \int_{\Omega} | u^{-}|^2 d\mathbf{x}  \leq \|u^-\|_H^2 \leq \lambda_{k'}  \int_{\Omega} | u^{-}|^2 d\mathbf{x}$, yields 
\begin{align}\label{eq:lem P-norm 2}
     \left(\frac{\lambda}{\lambda_{k'}} -1\right) \|u^-\|_H^2  \leq -B_{\lambda}(u^{-},u^{-}) \leq \left(\frac{\lambda}{\lambda_1} -1\right) \|u^-\|_H^2,
\end{align}
where $\lambda_{k'}:=\max\{\lambda_j: \lambda_j<\lambda\}$. 
%, one has $\lambda_1\leq \lambda_{k'}<\lambda$. 
Combining~\eqref{eq:lem P-norm 1}, \eqref{eq:lem P-norm 2} and the definition of $\|\cdot\|_P$, we obtain 
\[  c_+^2\|u^+\|_H^2 +\left( \frac{\lambda}{\lambda_{k'}}-1 \right)\|u^-\|_H^2 +  \|u^0\|_H^2 \leq \|u\|_P^2 \leq \|u^+\|_H^2 + \left( \frac{\lambda}{\lambda_1}-1 \right)\|u^-\|_H^2 + \|u^0\|_H^2. \]
The proof is completed by setting $c_1 = \min \big\{c_+,\sqrt{{\lambda}/{\lambda_{k'}}-1}\big\}$ and $c_2 = \max \big\{1,\sqrt{{\lambda}/{\lambda_{1}}-1} \big\}$.
\end{proof}

\begin{proof}[\bf Proof of Lemma~\ref{lem:unique global maximum}] 
(i) Since $w\notin L$, we have $w^+\not \equiv0$ and $[L,w] = [L,w^+/\|w^+\|_P]$. Thus we may assume $w \in H^+$ and $\|w\|_P=B_{\lambda}(w,w) =1$. By Sobolev embedding $H_0^1(\Omega) \hookrightarrow L^{p+1}$, $g\in L^{\infty}$, and Lemma~\ref{lem:equiv}, there exists a constant $c>0$ independent of $w$, such that
\[ E(tw)  = \frac{t^2}{2} - \frac{t^{p+1}}{p+1} \int_{\Omega} g|w|^{p+1} d\mathbf{x} \geq \frac{t^2}{2} - \frac{c}{p+1}t^{p+1},\quad \forall t>0.\]
Hence $E(tw)>0$ for sufficiently small $t>0$, and $\sup_{u \in [L,w]}E(u) >0$. Since the set $S_{w} = \{u \in \mathbb{R}w \oplus L: \|u\|_P = 1\}$ is compact and $g>0$ a.e. $\Omega$, we have $c_w:=\min_{u\in S_{w}}\int_{\Omega} g|u|^{p+1} d\mathbf{x}>0$.
%{\color{red}On the other hand, since $L$ is finite dimensional, the integral $\int_{\Omega} g|u|^{p+1} d\mathbf{x}$ can attain its minimum $c_w>0$ in the unit sphere $S_{w} = \{u \in \mathbb{R}w \oplus L: \|u\|_P = 1\}$.} 
Hence,
\[E(u) = \frac{1}{2}\left( \|u^{+}\|_P^2 - \|u^-\|_P^2\right) -\frac{\|u\|_{P}^{p+1}}{p+1}\int_{\Omega} g\left|\frac{u}{\|u\|_P}\right|^{p+1} d\mathbf{x} \leq \frac{1}{2}\|u\|_P^2 - \frac{c_w}{p+1}\|u\|_P^{p+1},\quad \forall u\in [L,w].\]
Thus $E(u) \to -\infty$ as $u\in[L,w]$ and $\|u\|_P \to \infty$. Choose $r>0$ such that $E\leq 0$ on $[L,w] \backslash B_r(0)$, where $B_r(0): = \{u\in H: \|u\|_P < r \}$. As a result, we have $\sup_{u\in [L,w]}E(u) = \sup_{u\in [L,w] \cap B_r(0)}E(u)$. The set $\overline{[L,w]} \cap \overline{B_r(0)}$ is compact because it lies in the finite-dimensional space $\mathbb{R}w\oplus L$. By continuity, $E$ attains its maximum on this set at some $u_0$. Since $E(u) \leq 0$ on $L$ and $\sup_{u\in [L,w]}E(u)>0$, $u_0\notin L$, so $u_0 \in [L,w]$. As an interior maximizer relative to $\mathbb{R}w\oplus L$, $u_0$ is stationary in the $w$- and $L$-directions, hence  $u_0\in \mathcal{M}$. 
     
(ii) Let $u\in\mathcal M$ and write $u+z = su+v \in [L,u]$, where $s>0$ and $v\in L$. Using $\langle E'(u),u\rangle = \langle E'(u),v\rangle =0$, we obtain 
   \begin{align}
   E(u+z)\!-\!E(u) &= \frac{s^2-1}{2}B_{\lambda}(u,u) \!+\! sB_{\lambda}(u,v) \!+\! \frac{1}{2}B_{\lambda}(v,v) \!+\! \frac{1}{p+1} \int_{\Omega }\left( g|u|^{p+1} - g|su+v|^{p+1} \right)d\mathbf{x}\notag \\
   & = -\frac{1}{2}\|v^{-}\|_P^2 + \int_{\Omega } g(\mathbf{x})h(s,\mathbf{x})
     d\mathbf{x},  \label{eq:integ_s}
     \end{align}
where 
\[h(s,\mathbf{x}) := \frac{s^2-1}{2}|u|^{p+1}   + s|u|^{p-1}uv + \frac{1}{p+1}(|u|^{p+1} - |su+v|^{p+1}), \quad s> 0.\]
We show that $h(s,\mathbf{x})\le0$ for $s\geq 0$ and determine when equality holds. 
For almost every fixed ${\bf x}\in \Omega$, regard $u=u({\bf x})$ and $v=v({\bf x})$ as scalars and write $h(s): = h(s,\bf{x})$. 
%This is a $C^1$ function of $s \geq 0$. 
If $u = 0$, then $h(s) = -{|v|^{p+1}}/({p+1}) \leq 0$ and $h(s)=0$ iff $v=0$. Suppose $u \not \equiv0$. Since $p>1$, 
\[h(0) = -\left(\frac{1}{2} -\frac{1}{p+1} \right)|u|^{p+1} -\dfrac{1}{p+1}|v|^{p+1}<0,\quad
\lim\limits_{s \rightarrow +\infty}h(s) = -\infty.\] 
By continuity, $h(s)$ attains its maximum on $[0,\infty)$ either at $0$ or at an interior critical point $s^*>0$. 
Moreover, $h'(s) = u(su+v)(|u|^{p-1} - |su+v|^{p-1})$.  
At such a critical point, $s^*u+v\in\{0,-u,u\}$, and direct substitution gives 
\[
h(s^*)=
\begin{cases}
\displaystyle
\left(-\frac{(s^*)^2+1}{2}+\frac1{p+1}\right)|u|^{p+1}<0,
& s^*u+v=0,\\
\displaystyle
-\frac{(s^*+1)^2}{2}|u|^{p+1}<0,
& s^*u+v=-u,\\
\displaystyle
-\frac{(s^*-1)^2}{2}|u|^{p+1}\le0,
& s^*u+v=u.
\end{cases}
\]
%if $s^*u+v = 0$, $h(s^*) = \left(({{-s^*}^2-1})/{2} +{1}/({p+1})\right)|u|^{p+1} <0$; 
%if $s^*u+v = -u$, $h(s^*) = -{(s^*+1)^2}|u|^{p+1}/{2} < 0$;
%if $s^*u +v = u$, $h(s^*) =  -{(s^*-1)^2}|u|^{p+1}/{2} \leq 0$, 
Thus the maximum is nonpositive. In the last case, equality requires $s^* = 1$ and $v=0$.  
The pointwise estimates imply that equality in \eqref{eq:integ_s} requires $v=0$ and $(s-1)u=0$ a.e.  
%The proof is completed.   
\end{proof}

\begin{proof}[\bf Proof of Lemma~\ref{lem:E_neg_def}]
Using $\langle E'(u),u\rangle=\langle E'(u),\phi \rangle =0$, $\forall \phi\in L$, a direct calculation gives 
\begin{align*}
   	\langle E''(u)(tu+\phi),tu+\phi \rangle 
    %& = t^2\langle E''(u)u,u\rangle + 2t\langle E''(u)u,\phi\rangle + \langle E''(u)\phi,\phi \rangle \\
   	%&= - (p-1)t^2\int_{\Omega} g|u|^{p+1}d\mathbf{x}  - 2 (p-1)t\int_{\Omega} g|u|^{p-1}u\phi d\mathbf{x} +B_{\lambda}(\phi,\phi) - p\int_{\Omega} g|u|^{p-1}\phi^2 d\mathbf{x} \\
   	&= B_{\lambda}(\phi,\phi)-\int_{\Omega}g|u|^{p-1}\left[(p-1)(tu+\phi)^2+\phi^2\right]d\mathbf{x}
    \leq 0,\quad \forall t\in\mathbb{R},\,\phi\in L. 
   	\end{align*}
If equality holds, then $\phi\in H^0$ and $\int_{\Omega}g|u|^{p-1}\phi^2d\mathbf{x}=\int_{\Omega}g|u|^{p-1}(tu+\phi)^2d\mathbf{x}=0$. Thus $\phi=0$, and then $t=0$. In fact, a nonzero $\phi\in H^0$ is a Laplace eigenfunction and cannot vanish on $\{u\not\equiv 0\}$, a set of positive measure. 
   \end{proof}

 \begin{proof}[\bf Proof of Lemma~\ref{lem:proof of A3}]
Let $w \in H^+$ satisfying $\|w\|_P =1$. % and $t\geq 0$. 
    % Then
 	% \[E(t\omega) = \frac{1}{2}\|t\omega\|_P^2 - \frac{1}{p+1}\int_{\Omega} g|t\omega|^{p+1}d\mathbf{x}.\]
By Sobolev-embedding $H \hookrightarrow L^{p+1}(\Omega)$ and the equivalence of  $P$- and $H$-norms, we obtain
 \begin{align}\label{eq:E_lower}
 	E(tw) = \frac{1}{2}\|tw\|_P^2 - \frac{1}{p+1}\int_{\Omega} g|tw|^{p+1}d\mathbf{x}   \geq \frac{1}{2}t^2 - \frac{t^{p+1}}{p+1}C\|g\|_{L^\infty}:=h(t),\quad t\geq 0,
 	\end{align}
where $C>0$ is a constant independent of $w$. 
%Define $h(t):= \frac{1}{2}t^2 - \frac{|t|^{p+1}}{p+1}C\|g\|_{L^\infty}$.  
The function $h(t)$ attains its global maximum $\eta=h(t_*)=(p-1)t^2_*/(2(p+1))>0$ at $t_* = \left( {C\|g\|_{L^\infty}}\right)^{-{1}/({p-1})}$. 
%Clearly, $h(t)$ attains a global maximum $\eta>0$ at $t^* = \left( \frac{1}{C\|g\|_{L^\infty}}\right)^{\frac{1}{p-1}}$ when restricted to $t \in (0,\infty)$.
%In particular, $\eta$ is independent of $w$. 
%It's worth noting  that $\eta$ is a constant independent of $w$.
For $u\in\mathcal{M}$, $u^+\not\equiv 0$. 
By Lemma~\ref{lem:unique global maximum}, $u$ is the global maximizer of $E$ on $[L,u^+/\|u^+\|_P]$. 
Hence 
\[E(u) \geq \max_{t > 0}E(t u^+/\|u^+\|_P)\geq h(t_*)=\eta.%\max_{t > 0}h(t) \geq \eta.
\] 
Moreover, the energy decomposition gives 
\[\frac{1}{2}\|u^+\|_P^2\geq \frac{1}{2}\|u^+\|_P^2 - \frac{1}{2}\|u^-\|_P^2 - \frac{1}{p+1}\int_{\Omega}g|u|^{p+1}d\mathbf{x}= E(u)\geq \eta.\] 
Thus, by norm equivalence, $\|u^+\|_H \geq \tilde{C} \|u^+\|_P \geq \tilde{C}\sqrt{2\eta}$, where $\tilde{C}>0$ is a constant independent of $u$. 
     % Hence $dist(\mathcal{M},L) = \inf_{u\in \mathcal{M}}dist(u,L)\geq C\sqrt{2\eta}$.
Finally, the Nehari identity $\langle E'(u), u\rangle =
B_{\lambda}(u,u)-\int_\Omega g|u|^{p+1}\,d {\bf x}
= 0$ yields 
\[\int_{\Omega} g|u|^{p+1} d\mathbf{x}=\dfrac{2(p+1)}{p-1}E(u)  \geq\dfrac{2(p+1)}{p-1} \eta.\] 
The conclusion follows by taking $\delta = \min\{\eta,\tilde{C}\sqrt{2\eta}, {2(p+1)\eta}/({p-1})\}>0$.
 \end{proof}

\begin{proof}[\bf Proof of Lemma~\ref{lem:u is bound}] 
By the spectral decomposition, 
for $u\in \mathcal{E}_{C}$, $\|u\|_P^2=\|u^+\|_P^2+\|u^-\|_P^2+\|u^0\|_P^2$. 
Thus, by norm equivalence, it suffices to bound three components uniformly in $P$-norm. 

(i) We first bound $\|u^+\|_P^2$ and $\|u^-\|_P^2$. 
For all $u \in \mathcal{E}_{C}\subset \mathcal{M}$, the Nehari identity yields 
%$\langle E'(u),u\rangle = 0$ implies
%hence $
%       \|u^+\|_P^2 - \|u^-\|_P^2 = \int_{\Omega} g|u|^{p+1}d\mathbf{x}$. 
%Therefore, 
\begin{align}\label{eq: for bound u}
  0\leq \|u^+\|_P^2 - \|u^-\|_P^2 =\int_{\Omega} g|u|^{p+1}d\mathbf{x} = \frac{2(p+1)}{p-1}E(u) \leq \frac{2(p+1)}{p-1}C, \quad \forall\; u\in \mathcal{E}_{C}.  
\end{align}
%   In particular, $\|u^-\|_P \leq \|u^+\|_P$. 
Since $u^-+u^0 \in L$, the constraints defining $\mathcal M$~\eqref{eq:N for indef} give 
$\langle E'(u),u^+ \rangle = \langle E'(u),u \rangle - \langle E'(u),u^- + u^0 \rangle=0$. 
By spectral orthogonality, this is equivalent to $\|u^{+}\|_P^2 =  \int_{\Omega} g|u|^{p-1}uu^{+} d\mathbf{x}$. 
Applying H\"older's inequality, the Sobolev embedding $H_0^1(\Omega) \hookrightarrow L^{p+1}$, and norm equivalence, we obtain 
\begin{align}\label{eq: for bound u 1}
  \|u^{+}\|_P^2 \leq  \left(\int_{\Omega} \left(g|u|^{p}\right)^{\frac{p+1}{p}}d\mathbf{x}\right)^{\frac{p}{p+1}} \left(\int_{\Omega} |u^{+}|^{p+1}d\mathbf{x}\right)^{\frac{1}{p+1}}  \leq \|g\|_{L^\infty}^{\frac{1}{p+1}} \left(\frac{2(p+1)}{p-1}C\right)^{\frac{p}{p+1}} \tilde{C}\|u^+\|_P,
\end{align}
where $\tilde{C}>0$ is a constant independent of $u$. 
Since $u\notin L$, we have  $u^+\not\equiv0$. 
Dividing \eqref{eq: for bound u 1} by $\|u^{+}\|_P$ therefore yields a uniform bound for $\|u^+\|_P$ on $\mathcal{E}_{C}$. 
The bound for $\|u^-\|_P$ follows from~\eqref{eq: for bound u}. 
%Thus both $\|u^+\|_P$ and $\|u^-\|_P$ are  uniformly bounded in $\mathcal{E}_{C}$. 
% \[ \|u^-\|_P \leq \|u^+\|_P \leq \|g\|_{\infty}^{\frac{1}{p+1}} \left(\frac{2(p+1)}{p-1}C\right)^{\frac{p}{p+1}} \tilde{C} = C_1.\]

(ii) It remains to bound $\|u^0\|_P^2$. 
Define $q(z):=\left(\int_\Omega g|z|^{p+1} d\mathbf{x}\right)^{1/(p+1)}$, $z\in H^0$. 
Since $g>0$ a.e., $q$ defines a norm on $H^0$. 
Using $u^0 = u -u^+ -u^-$ and the triangle inequality in $L^{p+1}(\Omega)$, we obtain 
\begin{align}\label{eq:gu0}
    %\left(\int_{\Omega}g|u^0|^{p+1} d\mathbf{x} \right)^{\frac{1}{p+1}}
    q(u^0)= \|g^{\frac{1}{p+1}}u^0\|_{L^{p+1}} \leq \|g^{\frac{1}{p+1}}u\|_{L^{p+1}} + \|g^{\frac{1}{p+1}}u^+\|_{L^{p+1}} + \|g^{\frac{1}{p+1}}u^-\|_{L^{p+1}}. 
\end{align}
The first term $\|g^{{1}/({p+1})}u\|_{L^{p+1}}$ on the right-hand side of~\eqref{eq:gu0} is uniformly bounded by~\eqref{eq: for bound u}. 
By Sobolev embedding and norm equivalence, $\|g^{{1}/({p+1})}u^+\|_{L^{p+1}}$ and $\|g^{{1}/({p+1})}u^-\|_{L^{p+1}}$ are bounded by constant multiples of $\|u^+\|_P$ and $\|u^-\|_P$, respectively, and are therefore uniformly bounded. 
The preceding estimates show that $q(u^0)$ is uniformly bounded. 
As $H^0$ is finite-dimensional, norm equivalence gives a uniform bound for $\|u^0\|_P$. 
All three components are therefore uniformly bounded in $P$-norm, and the desired $H$-bound follows.
%The proof is completed.
\end{proof}

\begin{proof}[\bf Proof of Lemma~\ref{lem:PS condition}]
Let $\{u_n\} \subset \mathcal{M}$ have bounded energies and satisfy $\|g_n\|_H\to0$, where $g_n:=\nabla_{\mathcal M}E(u_n)$. 
By \eqref{eq:traditional projection}, for every $u_n$, there exists $\boldsymbol{t}^n = (t_0^n, t_1^n,\cdots,t_{k-1}^n)^T\in\mathbb R^k$ such that
\begin{align}\label{eq: for lem PS 1}
g_n=\nabla E(u_n)-\sum_{j=0}^{k-1}t_j^n\nabla G_j(u_n).
\end{align}
We establish that $E'(u_n)\to 0$ by showing that $\mathbf{t}^n \to 0$ as $n \to \infty$ and \(\nabla G_j(u_n)\) is bounded for all $n$ and $j =0, 1,\cdots,k-1$. Since $\{E(u_n)\}$ is bounded, it follows from Lemma~\ref{lem:u is bound} that $\{u_n\}$ is bounded in $H$. Then we  apply a compactness argument to obtain a strongly convergent subsequence with limit in $\mathcal{M}$.

Firstly, we prove that $\mathbf{t}^n \to 0$ as $n \to \infty$. Since $H^0=\{0\}$, we have $L=H^-$. 
Set
\[
\phi_n:=\sum_{j=1}^{k-1}t_j^ne_j\in L,\qquad
\xi_n:=t_0^nu_n+\phi_n,\qquad
S_n:=\sum_{j=0}^{k-1}|t_j^n|.
\]
The constraints defining $\mathcal M$ and the derivative formulas for $G_j$ give 
\begin{align}\label{eq: for lem PS 3}
(g_n,\xi_n)_H
=-\langle E''(u_n)\xi_n,\xi_n\rangle.
\end{align}
For $u_n\in\mathcal M$ and $\phi_n\in L$, the constraints and completion of the square give
\begin{align*}
-\langle E''(u_n)\xi_n,\xi_n\rangle
&=\|\phi_n\|_P^2
+p\int_\Omega g|u_n|^{p-1}
\left(\phi_n+\frac{p-1}{p}t_0^nu_n\right)^2d{\bf x}
+\frac{p-1}{p}(t_0^n)^2\int_\Omega g|u_n|^{p+1}d{\bf x}\\
&\ge c_0\bigl(\|\phi_n\|_H^2+(t_0^n)^2\bigr)\geq c S_n^2,
\end{align*}
where $c_0, c>0$  are  independent of $u_n$ and $\mathbf{t}^n$, by Lemma~\ref{lem:proof of A3} and norm equivalence.  Together with \eqref{eq: for lem PS 3}, and the boundedness of ${u_n}$, we obtain
\[
cS_n^2
\le-\langle E''(u_n)\xi_n,\xi_n\rangle
=(g_n,\xi_n)_H
\le C\|g_n\|_H S_n,
\]
where $C>0$ is independent of $u_n$ and $\mathbf{t}^n$. 
Consequently,
$S_n\le C\|g_n\|_H/c\to0$, with the inequality trivial when $S_n=0$, which completes the proof that $\mathbf{t}^n \to 0$ when $n \to \infty$. 

Secondly, we establish that $\nabla G_j(u_n)$ is bounded for all $n$ and $j =0,1,\cdots,k-1$. 
By Poincar\'{e}'s inequality, Sobolev embedding, and H\"older’s inequality, we obtain, for every $v\in H$,
\begin{align*}
|\langle G_0'(u_n),v\rangle|
&=\left|
2B_\lambda(u_n,v)
-(p+1)\int_\Omega g|u_n|^{p-1}u_nv\,d\mathbf x
\right| \\
&\le
\left(2C_B\|u_n\|_H
+(p+1)C_S^{p+1}\|g\|_{L^\infty}
\|u_n\|_H^p \right)\|v\|_H.
\end{align*}
where $C_B>0$ and $C_S>0$ are constants independent of $u_n$ and $v$. 
Similarly, for $j=1,\ldots,k-1$, 
\begin{align*}
|\langle G_j'(u_n),v\rangle|
&=\left|
B_\lambda(v,e_j)
-p\int_\Omega g|u_n|^{p-1}ve_j\,d\mathbf x
\right|%\\
%&\le C_B\|v\|_H\|e_j\|_H +p\|g\|_{L^\infty}\|u_n\|_{L^{p+1}}^{p-1}\|v\|_{L^{p+1}}\|e_j\|_{L^{p+1}}\\
\le
\left(
C_B+p C_{\mathrm S}^{p+1}\|g\|_{L^\infty}\|u_n\|_H^{p-1}
\right)\|e_j\|_H\|v\|_H.
\end{align*}
Since $\{u_n\}$ is bounded in $H$ and each $e_j$ is fixed, taking $\|\nabla G_j(u_n)\| = \sup_{v \in H, \|v\|_H = 1} |\langle G_j'(u_n), v\rangle|$ yields that $\nabla G_j(u_n)$ is bounded in $H$  for all $n$ and $j =0,1,\cdots,k-1$. 

Finally, we establish that $\{u_n\}$ possesses a  convergent subsequence with limit in $\mathcal{M}$.   Since $\{u_n\}$ is bounded, it admits a subsequence $\{u_n\}_{\mathcal{K}}$ that converges weakly to some  $\tilde{u} \in H$. By the compact Sobolev embeddings, we further have $u_n \to \tilde{u}$ strongly as $n\in \mathcal{K} \to \infty$ in $L^2(\Omega)$ and $L^{p+1}(\Omega)$. 
Set $d_n:=u_n-\tilde u$. 
Testing $E'(u_n)$ against $d_n$, we obtain
\begin{align*}
\|d_n\|_H^2
=\langle E'(u_n),d_n\rangle
+\lambda\int_\Omega u_nd_n d{\bf x}
+\int_\Omega g|u_n|^{p-1}u_nd_n d{\bf x}
-(\tilde u,d_n)_H.
\end{align*}
The above proofs show that $E'(u_n) \to 0$ as $n \to \infty$. Together with the boundedness of ${u_n}$ in $H$, the fact that $d_n \to 0$ in $L^2(\Omega)$ and $L^{p+1}(\Omega)$, and H\"older's inequality,  every term on the right-hand side tends to zero. 
Hence the subsequence $\{u_n\}_{\mathcal{K}}$ converges to  $\tilde{u}$ strongly in $H$. 
Furthermore, by continuity of the constraints, $G_j(\tilde u)=0$ for $j=0,\ldots,k-1$. 
Lemma~\ref{lem:proof of A3} and strong convergence imply
\[
\|\tilde u^+\|_H
=\lim_{n\to\infty, n\in \mathcal{K}}\|u_n^+\|_H
\ge\delta>0.
\]
Thus $\tilde u\notin L$, and therefore $\tilde u\in\mathcal M$. 
%The proof completes. 
\end{proof}

% \bibliographystyle{abbrv}

% \bibliography{ref}

% \normalsize
\end{document}